\documentclass[11pt]{amsart}

\usepackage[margin=1in]{geometry}

\newcommand{\VV}{\mathcal{V}}
\newcommand{\sM}[1]{M(#1)}
\usepackage{amsfonts}
\usepackage{amssymb}
\usepackage{array}
\usepackage{mathrsfs}

\usepackage{bbm}

\newcommand*{\kk}{\textrm{{\usefont{U}{bbm}{m}{n}k}}}
\newcommand{\e}{\mathtt{e}}

\usepackage{xcolor}
\usepackage{tikz-cd}
\usepackage{tikz}
\usetikzlibrary{backgrounds}
\usetikzlibrary{shapes.misc}

\usepackage{Style/TiltingModuleHoms}
\usepackage{Style/TiltingModuleLattices}
\usepackage{Style/VerModules}
\usepackage{Style/style2}
\usepackage{caption}

\usepackage[colorlinks]{hyperref}
\hypersetup{
colorlinks = true,
citecolor = cyan,
filecolor = magenta,
linkcolor = blue,
urlcolor=magenta
}
\usepackage[nameinlink,noabbrev]{cleveref}

\newcommand{\eqr}[1][\phantom{\rm(Z5)}]{\overset{\mathrm{#1}}{=}}

\newcommand{\Up}[1]{\mathrm{U}_{#1}}
\newcommand{\Down}[1]{\mathrm{D}_{#1}}

\renewcommand{\e}{\mathtt{e}}
\DeclareMathOperator{\TL}{TL}
\DeclareMathOperator{\Tilt}{\mathbf{Tilt}}
\DeclareMathOperator{\Ver}{\mathbf{Ver}}
\DeclareMathOperator{\sver}{\underline{\mathbf{Ver}}}

\title{Tensor Triangular Geometry for the Higher Verlinde Category \(\Ver_8^+\)}
\author{Andrew Aguilar, Wolfgang Allred, Charlie Magland, Ian Martin}
\date{\today}

\begin{document}
\maketitle

\begin{abstract}
    We study the Balmer spectrum and support theory of the stable category $\underline{\Ver}_{8}^+$. We describe $\Ver_8^+$ as $\mmod\cA$ for $\cA$ a finite-dimensional special biserial algebra, which makes it of tame representation type. We then construct the stable AR-quiver, which provides a rich enough structure that the central cohomological support $\mathcal{V}(-)$ satisfies the tensor product property. With $\VV(-)$ a support datum, we show that the Balmer spectrum $\operatorname{Spc} \underline{\Ver}_8^+ \cong \operatorname{Proj} \h^*(\Ver_8^+)$ and extend this to the spectrum of $\underline{\Ver_8}$. Finally, we provide insight into this result by comparison with the tensor triangular geometry of the Klein four group.
\end{abstract}

\tableofcontents

\newpage

\section{Introduction}

Studying the representation theory of groups $G$ over fields $\kk$ of positive characteristic $p > 0$ using the geometry of their cohomology ring $H^*(G,\kk)$ dates back to Quillen's stratification \cite{Quillen1971} and the rank varieties of Carlson \cite{Carlson1983}. Carlson and Avrunin--Scott developed the theory of support varieties for modules over group algebras \cite{AvruninScott1982}, and more generally, Snashall, Solberg, and Erdmann for self-injective algebras $A$ using the Hochschild cohomology $HH^*(A)$ \cite{SnashallSolberg2004,ErdmannEtAl2004}. In \cite{benson1997thick}, Benson--Carlson--Rickard synthesized the classification of thick tensor ideals for the stable module category $\operatorname{stmod}(\kk G)$ via specialization-closed subsets of $\operatorname{Proj}H^*(G,\kk)$. \cite{FriedlanderPevtsova2007} developed $\pi$-points for support theory of modules of finite group schemes. Ultimately, these concepts were recast by classification of the localizing tensor ideals in the big stable module category using local cohomology and support \cite{BIK11Ann, BIKP18}. 

In 2005, Balmer introduced tensor triangular geometry \cite{Balmer2005Spectrum}, which unified the geometric concepts being used in representation theory, homotopy theory, and algebraic geometry. Balmer described taking any essentially small tensor triangulated category $\mathcal{T}$ and associating a topological space $\operatorname{Spc}\mathcal{T}$ consisting of the prime thick tensor ideals of $\mathcal{T}$. The spectrum is the universal support for $\mathcal{T}$. Balmer showed the existence of a comparison map $\rho$ relating the spectrum to familiar support theories. Moreover, for a finite group scheme $G$ over a field $\kk$, the spectrum may be identified with $\operatorname{Proj}H^*(G,\kk)$, that is, $\rho$ is a homeomorphism \cite{FriedlanderPevtsova2007}. This map is conjectured to be a homeomorphism more generally for any finite tensor category \cite{NakanoVashawYakimov2024}.

Bergh--Plavnik--Witherspoon have developed the support theory for finite tensor categories via the action of the cohomology ring of the tensor unit \cite{BerghPlavnikWitherspoon2021, BerghPlavnikWitherspoon2024}. Although they assume finite generation, there are substantial results regarding the properties of complexity, realization, and, possibly most important for our work, the tensor product property. With the general setup of the spectrum on the categorical side and support theory on the cohomological side, it becomes apparent that new examples are necessary beyond the classical group scheme case.

Natural candidates for examples are the higher Verlinde categories $\mathbf{Ver}_{p^n}$ and $\mathbf{Ver}_{p^n}^+$. Deligne's theorem in characteristic $0$ states that symmetric tensor categories of moderate growth admit a fiber functor to $\mathbf{sVec}_{\kk}$, which describes all such categories in terms of $\mathbf{sVec}_{\kk}$. The higher Verlinde categories were proposed as analogues of $\mathbf{sVec}_{\kk}$ in characteristic $p>0$ by Benson, Etingof, and Ostrik in \cite{BensonEtingofOstrik2023}, wherein they conjectured that every symmetric tensor category of moderate growth in positive characteristic fibers over one of the higher Verlinde categories. Coulembier and Flake recently resolved this conjecture in the affirmative for the finite case in \cite{CoulembierFlake2026BEO}.
Thus, understanding these categories and their geometry is a fundamental part of understanding finite tensor categories in positive characteristic.

In this paper, we calculate the Balmer spectrum of \(\underline{\Ver_8^+}\), the first higher Verlinde category to have a nontrivial spectrum, and show that in this case, \(\rho : \spc(\underline{\Ver_8^+}) \to \Proj(H^\ast(\Ver_8^+))\) is a homeomorphism. In \cref{sec:balmer_spectrum} we prove the main theorem.

\begin{mainthm}[\Cref{thm:balmer_homeo}]
    The comparison map \(\rho : \spc(\underline{\Ver_8^+}) \to \Proj(H^\ast(\Ver_8^+)) \cong \mathbb P_\kk^{\mathbbm 1}\) is a homeomorphism.
\end{mainthm}

The paper is organized as follows. In \cref{sec:Ver8_algebra} we examine the abelian structure of \(\Ver_8^+\). As an abelian category, $\Ver_8^+$ is the category of finite-dimensional modules for a finite-dimensional $\kk$-algebra, which we will denote as $\cA$, coming from the endomorphisms of certain tilting modules of \(\SL_2\). We study the structure of this algebra $\cA$ by explicitly describing maps between these tilting modules. This is an application of the work done in \cite{TubbenhauerWedrich2021}. Because $\cA$ is basic and connected we can identify its Gabriel quiver, which has been classified in \cite{Erdmann1990} to be special biserial. 
This means $\cA$ is tame and its non-projective indecomposable modules are determined combinatorially by strings and bands. In \cref{sec:indecomposables} we give a classification of the string and band modules associated to \(\cA\). We then use this classification to describe the stable Auslander--Reiten quiver of $\cA$.
\begin{mainthm}[\Cref{QuiverA}]
    The stable AR-quiver of the algebra $\cA $ has the following components:

    \begin{enumerate}
        \item Infinitely many $1$-tubes, each consisting of band modules $M_{\lambda,n,w^\ast}$ for each fixed $\lambda \in \kk^{\times}$,
        \item A $1$-tube consisting of the strings $B^k$ for each $k \geq 0$,
        \item A $3$-tube consisting of the strings $C^k_i,D^k_i$ and $E^k_i$ for each $k \geq 0$ and $i \in \{1,2,3\}$, and
        \item A component of tree type $A_\infty^\infty$ containing all strings $R^k_i$ for each $k  \in \mathbb Z$ and $i \in \{1,2,3\}$.
    \end{enumerate}
\end{mainthm}
It is the rich structure of the AR-quiver which allows for so much to be said about the category. 

To study the support theory of the stable category $\underline{\Ver}_8^+$, we begin by establishing basic, but key, cohomological facts. Namely, we describe the generators of the cohomology ring $\h^*(\Ver_8^+)$ explicitly and show it has $\operatorname{Proj} \h^*(\Ver_8^+) \cong \mathbb{P}_\kk^1$, recovering a special case in \cite{BensonEtingof2022}. We then use these explicit descriptions to write the point modules and detail the support for all non-projective indecomposable modules. In this case, we use the support defined in \cite{BIK08}. This sets us up for the following theorem which gives the key property needed to prove our main result.

\begin{mainthm}[\Cref{thm:FullSupport}]
    The cohomological support $(\operatorname{Proj}\h^*(\Ver_{8}^{+}),\VV(-))$ satisfies the tensor product property. In particular, it is a support datum in the sense of \cite[Definition~3.1]{Balmer2005Spectrum}.
\end{mainthm}
From this, we conclude in \cref{sec:balmer_spectrum} that the comparison map $\rho: \operatorname{Spc} \underline{\Ver}_8^+ \to \operatorname{Proj} \h^*(\Ver_8^+)$ is a homeomorphism. Additionally, we explicitly describe the structure of each prime tensor ideal in $\operatorname{Spc} \underline{\Ver}_8^+$. We also show that the embedding of \(\Ver_8^+\) into \(\Ver_8\) induces a homeomorphism on spectra of their stable categories.

Finally, in \cref{sec:klein_four}, we describe a relationship between our algebra $\cA$ and the group algebra $\kk V_4$ of the Klein four group, which provides some insight into our computations. In particular, we may realize $\kk V_4$ as a corner subalgebra of $\cA$, which allows for comparison of modules via restriction and induction. These functors do not pass to the stable category, so the resulting comparison is of a combinatorial nature rather than functorial. Combined with an analysis of the tensor product, this gives a promising strategy for a general approach to tensor triangular geometry of higher Verlinde categories.

\addtocontents{toc}{\protect\setcounter{tocdepth}{1}}

\subsection*{Acknowledgements} The authors thank their advisor, Julia Pevtsova, for her mentorship and guidance throughout the project.  They also thank Justin Bloom for helpful conversations. The authors were partially supported by NSF grant DMS-2601732, the Lind Dissertation Fellowship, and the McKibben-Merner Fellowship.

\subsection*{AI Disclosure} AI was used in the proofreading and editing of this paper. In this process, a cleaner proof of \cref{Cascade} was obtained. There was no AI assistance in any of the original proofs.

\addtocontents{toc}{\protect\setcounter{tocdepth}{2}}

\subsection{Notation and Conventions}

Throughout, \(\kk\) is an algebraically closed field of characteristic 2. For a \(\kk\)-algebra \(\cA\), we will denote the category of finite-dimensional left \(\cA\)-modules by \(\mmod \cA\). All modules are left modules. We read paths on quivers left to right, so multiplication on the left is precomposition.

The stable module category is \(\underline{\mmod} \cA\) with \(\underline{\Hom}_\cA(-,-)\) denoting stable hom. For any finite tensor category \(\mathcal T\), we denote its stable category by \(\underline{\mathcal T}\). We use \(\Omega\) to denote the syzygy of a module, and \(\Omega^{-1}\) for the shift of a generic triangulated category. The Auslander--Reiten translation is denoted by \(\tau\). In our case, \(\tau\) agrees with \(\Omega^2\).

For a set \(S\) of objects in a tensor triangulated category \(\mathcal T\), \(\operatorname{thick}(S)\) gives the thick subcategory generated by \(S\). We denote the lattice of thick subcategories of \(\mathcal T\) by \(\operatorname{Thick}(\mathcal T)\) with partial order given by inclusion. The join of two thick subcategories \(\mathcal K\) and \(\mathcal K'\) is \(\operatorname{thick}(\mathcal K \cup \mathcal K')\). The meet is their intersection.

While our main reference for cohomological support is \cite{BIK08}, our notation follows \cite{NakanoVashawYakimovMilen2022}. We use \(\mathcal{V}(-)\) to denote the support of an object in \(\Proj(H^\ast(\Ver_8^+))\). For a homogeneous element \(\zeta : \Omega^d \mathbbm 1 \to \mathbbm 1\) of our cohomology ring, \(\mathcal Z(\zeta)\) is the set of homogeneous prime ideals containing \(\zeta\).

\section{The Algebra of \texorpdfstring{$\Ver_8^+$}{Ver⁺₈}}\label{sec:Ver8_algebra}
\subsection{Constructing \texorpdfstring{$\operatorname{Ver}_8^+$}{Ver⁺₈}}\label{sec:Tuben}
There are several ways of constructing the higher Verlinde categories; here, we will use the constructions and conventions of \cite{BensonEtingofOstrik2023}. Let $\Tilt$ denote the tensor subcategory of $\SL_2(\kk)$ tilting modules, where $\kk$ is an algebraically closed field of characteristic $p >0$. Given $m \in \NN$, let $T_m$ denote the unique indecomposable tilting module of highest weight $m$, and let $\mathbf{I}_n$ be the additive subcategory of $\Tilt$ generated by tilting modules of highest weight $m \geq p^n -1$, i.e. $\mathbf{I}_n := \langle T_m \in \Tilt \;|\; m \geq p^n - 1 \rangle$. Note that this is closed under tensor products.

Define $\Tilt_{n,p} \coloneqq \Tilt/\mathbf{I}_{n}$ to be the quotient of $\Tilt$ by the tensor ideal $\langle \mathbf{I}_n \rangle$, which consists of morphisms factoring through direct sums of $T_m$ with $m \geq p^n -1$. Note that this is a rigid monoidal Karoubian category, and its indecomposables are the $T_i$ with $0 \leq i \leq p^n -2 $.

To every prime power $p^{n}$ we assign $\mathbf{Ver}_{p^n} \coloneqq \mmod \mathcal{A}_{n,p}$ as an abelian category, where $\mathcal{A}_{n,p}$ is the algebra 
\[
	\mathcal{A}_{n,p} \coloneqq \left(\prod_{i,j = p^{n-1}-1}^{p^n-2} \Hom_{\Tilt_{n,p}}(T_i,T_j)\right)^{\text{op}}.
\]
There are also the even Verlinde categories. To construct these, we consider the full subcategory $\Tilt_{n,p}^+ = \langle T_m \in \Tilt_{n,p} \;|\; m \in 2\NN \rangle \subseteq \Tilt_{n,p}$ for which there is the corresponding $\mathbf{Ver}_{p^n}^{+} \subseteq \mathbf{Ver}_{p^n}$ defined via $\mathbf{Ver}_{p^n}^{+} = \mmod \mathcal{A}^+_{n,p}$ where 
\[
	\mathcal{A}_{n,p}^+ \coloneqq \left(\prod_{\substack{i,j = p^{n-1} -1 \\i,j \in 2\NN }}^{p^n - 2} \Hom_{\Tilt_{n,p}^{+}}(T_i,T_j)\right)^{\text{op}}
\]
The higher Verlinde categories inherit a symmetric tensor structure from $\SL_2(\kk)$ as follows: the projective indecomposables $P_i$ of $\mathbf{Ver}_{p^n}$ correspond to the tilting modules $T_i$ with $p^{n-1} -1 \leq i \leq p^{n} -2$, and the tensor structure on the $P_i$ descends directly from the $T_i$. This tensor structure may be extended from the $P_i$ to the rest of $\mathbf{Ver}_{p^n}$ by tensoring projective resolutions of objects and then taking the $0^{th}$ cohomology of the resulting complex. This induced tensor product is biexact and makes \(\Ver_{p^n}\) and \(\Ver_{p^n}^+\) finite symmetric tensor categories, in the sense of \cite{EGNO2015}. They are the abelian envelopes of \(\Tilt_{n,p}\) and \(\Tilt_{n,p}^+\), respectively. For details, see \cite[section 2]{BensonEtingofOstrik2023}.

\subsection{Morphisms of Tilting Modules}
In order to understand $\Ver_{p^{n}}$ or $\Ver_{p^{n}}^{+}$, we would like to compute $\cA_{n,p}$ or $\cA_{n,p}^{+}$, respectively. To do this, we need an explicit way to calculate compositions of homomorphisms in $\Tilt_{n,p}$. By construction, this means that, for each $p^{n-1}-1 \leq i,j \leq p^{n}-2$, we need to compute $\Hom_{\Tilt}(T_i,T_j)$ and then quotient out the morphisms that factor through direct sums of tilting modules in $\mathbf{I}_n$. Luckily, by \cite[proposition 3.5]{BensonEtingofOstrik2023}, the only such morphism is the zero morphism. Therefore, we have
\[
	\mathcal{A}_{n,p} = \End_{\Tilt}\left(\bigoplus_{i = p^{n-1}-1}^{p^{n}-2}T_{i}\right)^{\text{op}}
\]
Clearly, the analogous formula for $\cA_{n,p}^{+}$ holds.

Over the past few decades, much work has gone into understanding the internal structure of tilting modules, but work on homomorphisms between tilting modules has been much more sparse. Happily, Tubbenhauer and Wedrich provide a convenient framework for such computations in \cite{TubbenhauerWedrich2021}, and we shall use this as our main reference for the remainder of this section. We review some of the machinery developed therein before applying it. 

In \cite{TubbenhauerWedrich2021}, Tubbenhauer and Wedrich give a generators-and-relations presentation for the category of $\SL_2(\kk)$ tilting modules, $\Tilt$. They do this by identifying $\Tilt$ with the category of projective modules for the path algebra of an explicitly constructed quiver with relations. They denote this path algebra as $\mathsf{Z}_p$, where $p$ is of course the characteristic of the underlying field $\kk$.

\begin{theorem}\cite[Theorem A]{TubbenhauerWedrich2021}\label{thm:main-TW21}
	There is an isomorphism of $\kk$-algebras, 
	\[
		\mathsf{Z}_p \xrightarrow{\sim} \bigoplus_{i,j \in \NN}\Hom_{\Tilt}(T_i,T_j)
	\]
	which sends the constant path on the $i^{th}$ vertex to the idempotent for the summand $T_{i}$.
\end{theorem}

To construct $\mathsf{Z}_p$, Tubbenhauer and Wedrich go through the Temperley--Lieb category. This is a categorification of the Temperley--Lieb algebra, which is a diagram algebra that controls the finite-dimensional representation theory of $\SL_2(\kk)$. For $m \in \NN$, $T_m$ appears as a direct summand of $T_1^{\otimes m}$. The Temperley--Lieb algebra $\kk\TL_{n}(2)$ is isomorphic to $\End_{\SL_2(\kk)}(T_1^{\otimes n })$, and the idempotent in $\kk\TL_m(2)$ corresponding to $T_m$ is the $m^{th}$ $p$-Jones--Wenzl projector, denoted $\e_m$ which is a diagrammatic representation of the projection 
\[
	T_1^{\otimes m} \twoheadrightarrow T_m \hookrightarrow T_1^{\otimes m}.
\]
The $p$-Jones--Wenzl projectors are explicitly described in \cite{BLS2019}, and it is through a careful analysis of this description that Tubbenhauer and Wedrich are able to construct $\mathsf{Z}_p$. This provides a direct way to compute $\cA_{n,p}$ explicitly, shown in \cref{tab:MultTable}.

\begin{corollary}\label{cor:Z_p-to_A} 
Let $\e_i$ be the $i^{\text{th}}$ p-Jones--Wenzl projector in $\mathsf{Z}_p$, and let
\[
	\varepsilon_{n,p} := \sum_{i = p^{n-1}-1}^{p^n -2}\e_{i} \quad \text{and} \quad \varepsilon^+_{n,p} := \sum_{\substack{i = p^{n-1}-1 \\ i \in 2\NN}}^{p^n -2} \e_i.
\]
There are isomorphisms of $\kk$-algebras 
\[
	\cA_{n,p} \cong (\varepsilon_{n,p}\;\mathsf{Z}_p\;\varepsilon_{n,p})^{\text{op}} \quad \text{and} \quad \cA_{n,p}^{+} \cong (\varepsilon_{n,p}^+\;\mathsf{Z}_p\;\varepsilon_{n,p}^{+})^{\text{op}}.
\]
As a result, $\cA_{n,p}$ and $\cA_{n,p}^{+}$ are both basic algebras for any $n$ and $p$.
\end{corollary}
\begin{proof}
This immediately follows from \cite[proposition 3.5]{BensonEtingofOstrik2023} and \cref{thm:main-TW21}.
\end{proof}

\subsection{The Algebra $\cA$}\label{AlgConstruct}
We now turn our attention to the specific case of $\Ver_{8}^{+}$, which will be our focus for the remainder of the paper. From this moment on, $\kk$ is an algebraically closed field of characteristic $2$, we will simply write $\SL_{2}$ for $\SL_2(\kk)$, and we will denote $\cA \coloneqq \cA_{3,2}^{+}$.

Applying \cref{cor:Z_p-to_A}, we have
\[
	(\e_4+\e_6)\mathtt{Z}_2(\e_4+\e_6) \cong \End_{\Tilt}(T_4 \oplus T_6) \cong \mathcal{A}^{\text{op}}.
\]
Our goal is now to understand the left-hand side of the equation above. We will relegate these computations to the appendix, as they are somewhat tedious and do not reappear once the multiplication table of $\cA$ has been obtained.
\begin{proposition}\label{multtable}
    The algebra $\cA$ is 10-dimensional as a $\kk$-algebra and has multiplication given in \cref{tab:MultTable}.
\end{proposition}

\begin{proof}
     See Appendix A (\cref{appendixA}).
\end{proof}

\begin{table}
    \centering
    \[\begin{array}{|c|c|c|c|c|c|c|c|c|c|c|}
\hline
    & \e_4 & \e_6 & \gamma_1 & \gamma_2 & \beta_1 & \beta_2 & \delta_2 & \alpha_2 & \alpha_3 & \alpha_4 \\
\hline
    \e_4 & \e_4 & 0 & \gamma_1 & \gamma_2 & 0 & 0 & \delta_2 & 0 & 0 & 0 \\
\hline
    \e_6 & 0 & \e_6 & 0 & 0 & \beta_1 & \beta_2 & 0 & \alpha_2 & \alpha_3 & \alpha_4 \\

\hline
    \gamma_1 & 0 & \gamma_1 & 0 & 0 & 0 & \delta_2 & 0 & 0 & 0 & 0 \\
\hline
    \gamma_2 & 0 & \gamma_2 & 0 & 0 & \delta_2 & 0 & 0 & 0 & 0 & \gamma_1 \\
\hline
    \beta_1 & \beta_1 & 0 & 0 & \alpha_2 & 0 & 0 & 0 & 0 & 0 & 0 \\
\hline
    \beta_2 & \beta_2 & 0 & \alpha_2 & \alpha_3 & 0 & 0 & 0 & 0 & 0 & 0 \\
\hline
    \delta_2 & \delta_2 & 0 & 0 & 0 & 0 & 0 & 0 & 0 & 0 & 0 \\
\hline
    \alpha_2 & 0 & \alpha_2 & 0 & 0 & 0 & 0 & 0 & 0 & 0 & 0 \\
\hline
    \alpha_3 & 0 & \alpha_3 & 0 & 0 & 0 & 0 & 0 & 0 & 0 & \alpha_2\\
\hline
    \alpha_4 & 0 & \alpha_4 & 0 & 0 & 0 & \beta_1 & 0 & 0 & \alpha_2 & 0\\
\hline

\end{array}\]
    \caption{Multiplication table for $\cA $}
    \label{tab:MultTable}
\end{table}

\subsection{Structure of \texorpdfstring{$\cA $}{}}

As a module over itself, $\cA $ decomposes as the sum of two distinct projective indecomposables. Moreover, because $\cA $ is finite-dimensional, the top factors of these modules will be the unique simple modules.

The multiplication table described in \cref{tab:MultTable} shows that the projective indecomposable summands of $\cA$ have bases given by 
$$\{\e_6, \gamma_1,\gamma_2,\alpha_2,\alpha_3,\alpha_4\} \quad \text{and} \quad \{\e_4, \delta_2, \beta_1, \beta_2\}$$
which have Alperin and Loewy diagrams, in the sense of \cite{Alperin1980}, given below.

$$P_1 = \ProjOne = \ProjOneMaps \qquad P_2 = \ProjTwo=\ProjTwoMaps$$

Equivalently, $P_1 = \cA \cdot \e_6$ and $P_2 = \cA \cdot \e_4$. Indeed $\e_6$ and $\e_4$ are primitive orthogonal idempotents, but they are not central. The only central idempotents are $0$ and the unit, so $\cA $ is connected. It follows that the simple modules are
$$S_1 = P_1/\operatorname{rad}(P_1) \qquad S_2 = P_2/\operatorname{rad}(P_2)$$
which are both one-dimensional and are non-isomorphic. As described in \cite[Lemma 3.6]{BensonEtingofOstrik2023}, \(S_1\) is the monoidal unit of \(\Ver_8^+\). We will refer to \(S_1\) as \(\mathbbm 1\).

\begin{corollary} The algebra $\cA$ is connected and basic.
\end{corollary}

\subsection{The Gabriel Quiver of \(\cA\)}

Since $\cA $ is a basic and connected $\kk$-algebra, we may construct the quiver of $\cA $ as described in \cite[II.3]{AssemSkowronskiSimson2006}. From the multiplication table we can see that
$$\e_6(\operatorname{rad} \ \cA/\operatorname{rad}^2\cA)\e_6 = \operatorname{span}_\kk( \alpha_4),  \qquad \e_6(\operatorname{rad} \cA/\operatorname{rad}^2\cA)\e_4 = \operatorname{span}_\kk(\beta_2),$$
$$\e_4(\operatorname{rad} \cA/\operatorname{rad}^2\cA)\e_6 = \operatorname{span}_\kk( \gamma_2).$$
Note that for paths in a quiver, we read left to right, so in the quiver below $\gamma \beta$ is the path from the vertex $2$ to $1$ and back to $2$.

\begin{proposition}
The quiver $Q_{\cA }$ of $\cA $ is 
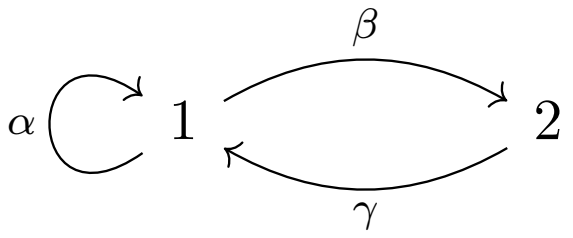
\[\begin{tikzcd}[ampersand replacement=\&]
	1 \&\& 2
	\arrow["{\alpha}", from=1-1, to=1-1, loop, in=145, out=215, distance=10mm]
	\arrow["{\beta}", bend left, from=1-1, to=1-3]
	\arrow["{\gamma}", bend left, from=1-3, to=1-1]
\end{tikzcd}\]
where the vertex $i$ corresponds to the projective indecomposable $P_i$. Moreover, the admissible ideal $\cI$, such that $\cA \cong \mathbbm{k}Q_\cA/\cI$, is given by 
$$\cI = (\alpha^2, \quad  \gamma\beta, \quad  \alpha\beta\gamma- \beta\gamma\alpha).$$
\end{proposition}

\begin{proof} Consider the path algebra $\kk Q_\cA$ of the above quiver. Indeed there is a surjective homomorphism $\varphi: \kk Q_\cA \to \cA $ sending \(e_1\) to \(\e_6\) and \(e_2\) to \(\e_4\) determined by
$$\varphi(\alpha) = \alpha_4 \qquad \varphi(\beta) = \beta_2 \qquad \varphi(\gamma) = \gamma_2.$$

The ideal $\cI = (\alpha^2, \gamma\beta, \alpha\beta\gamma-\beta\gamma\alpha)$ is contained in the kernel of $\varphi$ as can be checked using \cref{tab:MultTable}. Enumerating the elements of $\mathbbm{k}Q_\cA/\cI$ shows it has dimension $10$, the same as $\cA $, so $\ker \varphi = \cI$.
\end{proof}

This particular quiver has been classified.

\begin{corollary}\label{AlgProps}
    The algebra $\cA $ is of dihedral type and therefore of tame representation type. Furthermore, any dihedral type algebra is symmetric and therefore the Auslander--Reiten translation is the second syzygy: $\tau \cong \Omega^2$.
\end{corollary}

\begin{proof}
    Since $Q_{\cA}$ is exactly the quiver $2A$ in the list of \cite[proposition VI.5]{Erdmann1990} and $\cI$ is the ideal from \cite[theorem VI.8.1(i)]{Erdmann1990} with $k = 1$, it follows that $\cA $ is of dihedral representation type by \cite[theorem VI.10.2]{Erdmann1990}. The tame representation type follows from \cite[theorem VI.10.1]{Erdmann1990}.
\end{proof}

\section{Indecomposable \texorpdfstring{$\cA $}{text}-modules}\label{sec:indecomposables}

The purpose of this section is to classify the indecomposable objects of \(\Ver_8^+\) and determine its stable AR-quiver. The main result of this section, \cref{QuiverA}, describes this structure. Many of these results follow the theory of special biserial algebras outlined in \cite{Erdmann1990}.

The algebra \(\cA \) determined in the previous section is a self-injective \textit{special biserial} algebra, which admits a string algebra when quotiented by its socle. The non-projective indecomposable modules of $\cA$ are in bijective correspondence with the indecomposable modules of the string algebra $\cA /\soc \cA$, which we denote by \(\cA_S\) \cite[II.6.4]{Erdmann1990}. The representation theory of string algebras is particularly nice as it is completely determined by combinatorial data called \textit{strings} and $\textit{bands}$ \cite[main theorem of section~II.3]{Erdmann1990}.

The socle of \(\cA\) is generated by \(\alpha \beta \gamma\) and \(\gamma \alpha \beta\). Thus, our string algebra is
\[\cA_S = \kk Q_\cA / ( \alpha^2, \gamma \beta, \alpha \beta \gamma, \beta \gamma \alpha, \gamma \alpha \beta ).\]
Denote these quiver relations by the ideal \(\cI_S = ( \alpha^2, \gamma \beta, \alpha \beta \gamma, \beta \gamma \alpha, \gamma \alpha \beta )\). The indecomposable modules of \(\cA_S\) lift bijectively to the non-projective indecomposable modules of \(\cA\). By abuse of notation, we will denote the indecomposable modules of \(\cA\) the same as their corresponding indecomposable modules of \(\cA_S\).

\subsection{Strings and Bands of \(\cA _S\)}

String and band modules are both modules associated with words on the arrows of \(Q_\cA\) and their formal inverses, along with the two empty words $e_{1}$ and $e_{2}$ corresponding to the vertices $1$ and $2$ of $Q_{\cA}$. Let \(X\) be the set of generators of \(\cI_S\) and their inverses.
\begin{definition}
    A word \(w = w_1 w_2 \dots w_n\) is a \textit{string} if:
\begin{enumerate}
    \item For all \(1 \leq i < n\), \(t(w_i) = s(w_{i+1})\), where $s$ and $t$ are the source and target maps on the arrows of $Q_{\cA}$. Here if an arrow is inverted, its source and target are flipped.
    \item No letter is adjacent to its inverse.
    \item The word \(w\) contains no subwords in \(X\).
\end{enumerate}
Two strings are equivalent if one is the formal inverse of the other. A word \(w\) is a \textit{band} if it and every power of it is a string, and if it is not the proper power of another word. Two bands are equivalent if one is a rotation of the other or its inverse. For details and examples, see \cite[II.2]{Erdmann1990}.

\end{definition}

Given a string $w$, we may define the indecomposable string module $M(w)$ for $\cA_{S}$. Given any band $w$, we can construct the infinite family of indecomposable band modules \(\{M_{\lambda, n, w}\}_{\lambda \in \kk^\times}^{n \geq 1}\). These encompass all the indecomposable \(\cA_S\)-modules up to isomorphism, and are defined via the following construction.

\begin{construction}[String Modules]
    Let \(w = w_1 w_2 \dots w_\ell\) be a string. Define the string module \(M(w) = \bigoplus_{j=0}^\ell \kk x_j\) to be the \(\cA\)-module where each arrow \(\delta\) acts by
\[
\delta(x_{j}) = \begin{cases}
    x_{j-1} & \text{if}\ w_{j} = \delta, \\
    x_{j+1} & \text{if}\ w_{j+1}^{-1} = \delta, \\
    0 & \text{otherwise},
\end{cases}
\]
and for each vertex $i$ of $Q_{\cA}$,
\begin{equation}\label{eq:idempotent_action}
e_{i}x_{j} = \begin{cases}
    x_{j}, & j \geq 1 \text{ and } t(w_{j}) = i, \\
    x_{j}, & j = 0 \text{ and } s(w_{j+1}) = i, \\
    0, & \text{otherwise}.
\end{cases}
\end{equation}
\end{construction}
\begin{remark}
    We often represent string modules by the simpler diagrammatic description in~\cite[II.3]{Erdmann1990}, so for instance, the module $M(\alpha\gamma^{-1}\beta^{-1})$ can be described diagrammatically as 
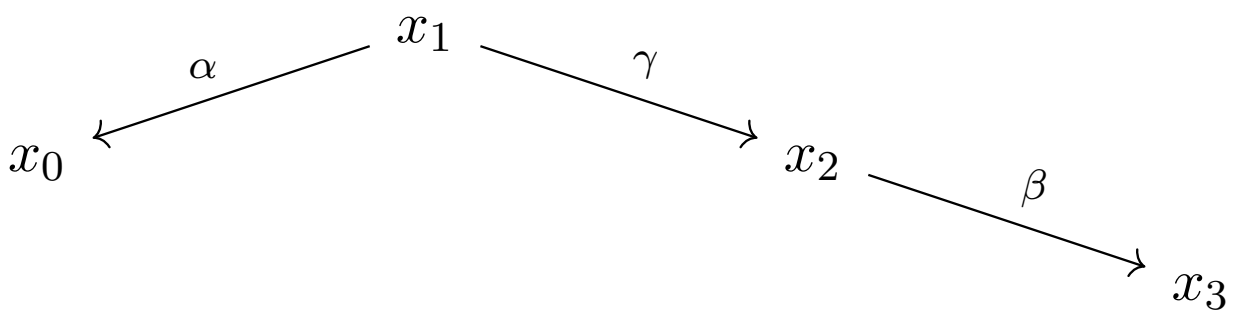
\[\begin{tikzcd}[row sep=small]
	&& {x_1} &&&& \\
	{x_0} &&&& {x_2} \\
	&&&&&& {x_3}
	\arrow["\alpha"', from=1-3, to=2-1]
	\arrow["\gamma", from=1-3, to=2-5]
	\arrow["\beta", from=2-5, to=3-7]
\end{tikzcd}\]

\begin{construction}[Band Modules]
    Let \(w = w_1 w_2 \dots w_\ell\) be a band, chosen up to equivalence so that $w_1$ is a direct letter and $w_\ell$ is an inverse letter, and fix \(n \in \mathbb Z_+\) and \(\lambda \in \kk^\times\). The band module \(M_{\lambda, n, w}\) is defined to be the \(n \ell\)-dimensional vector space \(\bigoplus_{\substack{0 \leq i \leq \ell-1}} X_i\) where \(X_i\) is an \(n\)-dimensional \(\kk\)-vector space with fixed ordered basis. Each arrow \(\delta\) maps \(X_i\) by the rule
    \[
    \delta(X_j) =
    \begin{cases}
        X_0 \text{ via } J_n(\lambda), & j = 1 \text{ and } w_1 = \delta,\\
        X_{j-1} \text{ via } I_n, & 2 \le j \le \ell-1 \text{ and } w_j = \delta,\\
        X_{j+1} \text{ via } I_n, & 1 \le j \le \ell-2 \text{ and } w_{j+1}^{-1} = \delta,\\
        X_0 \text{ via } I_n, & j = \ell-1 \text{ and } w_\ell^{-1} = \delta,\\
        0, & \text{otherwise.}
    \end{cases}
    \]
and \(e_i\) act via the identity on \(X_j\) whenever \(t(w_j) = i\) (or \(s(w_1) = i\) for \(j = 0\)) and zero otherwise.
\end{construction}

\begin{remark}
    We may also represent band modules by the diagrams of \cite[II.3]{Erdmann1990}, so the module \(M_{\lambda, n, \alpha \gamma^{-1} \beta^{-1}}\) is described as
    
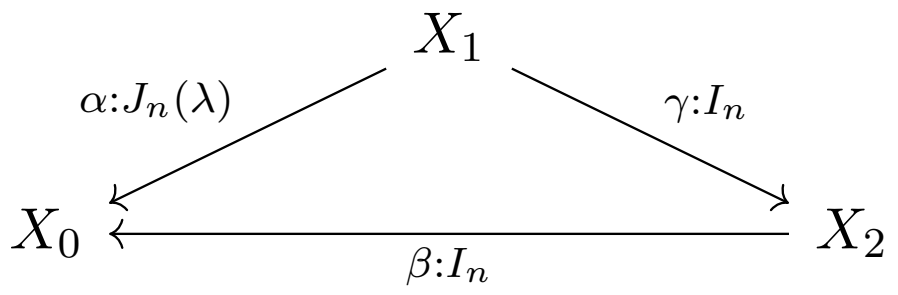
\[\begin{tikzcd}
	&& {X_1} && \\
	{X_0} &&&& {X_2}
	\arrow["{\alpha : J_n(\lambda)}"', from=1-3, to=2-1]
	\arrow["{\gamma : I_n}", from=1-3, to=2-5]
	\arrow["{\beta : I_n}", from=2-5, to=2-1]
\end{tikzcd}\]
\end{remark}

\end{remark}
As with any string algebra, each letter can be followed or preceded by at most two possible letters \cite[II.1.1]{Erdmann1990}. We record the potential predecessors and successors in \cref{tab:PredSucc}. To classify the string and band modules, we first establish some properties immediate from these definitions.

\begin{table}[h]
\renewcommand{\arraystretch}{1.5} \setlength{\arraycolsep}{12pt}
$$\begin{array}{|c|c|c|}
\hline
    \text{predecessor} & \text{letter} & \text{successor}\\
\hline
    \gamma, \beta^{-1}& \alpha & \gamma^{-1}, \beta\\ 
\hline
   \alpha, \alpha^{-1} & \beta & \gamma \\
\hline
   \beta & \gamma &  \alpha, \alpha^{-1}\\
\hline
   \gamma, \beta^{-1} & \alpha^{-1} & \gamma^{-1}, \beta\\
\hline
   \gamma^{-1}  & \beta^{-1} & \alpha, \alpha^{-1}\\
\hline
   \alpha, \alpha^{-1} & \gamma^{-1} & \beta^{-1}\\
\hline
\end{array}$$
    \caption{Pred-Succ table for arrows in $Q_\cA$}
    \label{tab:PredSucc}
\end{table}

\begin{lemma}\label{onlybc} Let $w = w_1...w_n$ be a string or a band. Then any subword of length two or more avoiding the letters \(\alpha\) and \(\alpha^{-1}\) can only be $\beta \gamma$ or $\gamma^{-1}\beta^{-1}$.
\end{lemma}

\begin{proof}
    The only words which can be composed of the letters $\gamma, \beta, \gamma^{-1}, \beta^{-1}$ are powers of the words $\beta \gamma$, $\gamma^{-1}\beta^{-1}$, $\gamma \beta$, and $\beta^{-1}\gamma^{-1}$. But $\gamma\beta,\beta^{-1}\gamma^{-1} \in X$, and $(\beta\gamma)^{k}$ and $(\gamma^{-1}\beta^{-1})^{k}$ contain $\gamma\beta$ or $\beta^{-1}\gamma^{-1}$ as a subword whenever $k >1$.
\end{proof}

\begin{lemma} \label{4subword}
    Every string or band of length at least four contains a rotation of \(\alpha \gamma^{-1} \beta^{-1}\) or its inverse as a subword.
\end{lemma}

\begin{proof}
    Let \(w\) be a string of length at least four. By \cref{onlybc}, \(w\) must contain \(\alpha\) or \(\alpha^{-1}\). By taking inverses, we may assume it contains the letter \(\alpha\).

    According to \cref{tab:PredSucc}, a word of length three or more starting with \(\alpha\) must begin with \(\alpha \gamma^{-1} \beta^{-1}\). Similarly, a word of length at least three ending in \(\alpha\) must end in \(\gamma^{-1} \beta^{-1} \alpha\).

    If \(\alpha\) is in the middle of the word, it must be either preceded by \(\beta^{-1}\) or succeeded by \(\gamma^{-1}\). If both are true, we are done. If \(w\) contains the subword \(\beta^{-1} \alpha \beta\), this is the end of the word, and it must be preceded by \(\gamma^{-1}\). Similarly, if \(w\) contains the subword \(\gamma \alpha \gamma^{-1}\), this is the beginning of the word and it must be succeeded by \(\beta^{-1}\). This exhausts all cases, and we are done.
\end{proof}

\begin{proposition}\label{strings}
    The strings for \(\cA_S\) are given by the sixteen families listed in \cref{tab:strings}.
  
\begin{table}[h]
    \centering
    \renewcommand{\arraystretch}{2}
    \begin{tabular}{|ccc|}
        \hline
        \(R_1^k := (\alpha \gamma^{-1} \beta^{-1})^k\) 
        & \(R_2^k := (\beta^{-1} \alpha \gamma^{-1})^k \beta^{-1}\) 
        & \(R_3^k := \gamma(\alpha \gamma^{-1} \beta^{-1})^k\) \\
        
        \(R_1^{-k} := (\gamma^{-1} \beta^{-1} \alpha)^k\) 
        & \(R_2^{-k} := (\gamma^{-1} \beta^{-1} \alpha)^k\beta\) 
        & \(R_3^{-k} := (\gamma^{-1} \beta^{-1} \alpha)^k \gamma^{-1}\) \\ 
        \hline
        
        & \(B^k := (\gamma^{-1} \beta^{-1} \alpha )^k \gamma^{-1} \beta^{-1}\) & \\ \hline
        
        \(C_1^k := (\beta^{-1} \alpha \gamma^{-1})^k\) 
        & \(C_2^k := (\alpha \gamma^{-1} \beta^{-1})^k \alpha \beta\) 
        & \(C_3^k := \gamma (\alpha \gamma^{-1} \beta^{-1})^k \alpha\) \\ \hline
        
        \(D_1^k := (\beta^{-1} \alpha \gamma^{-1})^k\beta^{-1} \alpha \beta\) 
        & \(D_2^k := (\alpha \gamma^{-1} \beta^{-1})^k \alpha\) 
        & \(D_3^k := \gamma(\alpha \gamma^{-1} \beta^{-1})^k \alpha \gamma^{-1}\) \\ \hline
        
        \(E_1^k := (\beta^{-1} \alpha \gamma^{-1})^k \beta^{-1} \alpha \) 
        & \(E_2^k := (\alpha \gamma^{-1} \beta^{-1})^k \alpha \gamma^{-1} \) 
        & \(E_3^k := \gamma(\alpha \gamma^{-1} \beta^{-1})^{k+1} \alpha \beta\) \\ \hline
    \end{tabular}
    \vspace{0.2cm}

    \caption{Strings for $\cA_{S}$, \(k \geq 0\)}
    \label{tab:strings}
\end{table}
Note that \(R_i^0\) and \(R_i^{-0}\) agree for each \(i\), so we may group these into the families \(R_1^k\), \(R_2^k\), and \(R_3^k\) for \(k \in \mathbb Z\). The empty words \(R_1^0\) and \(C_1^0\) correspond to the trivial strings \(e_1\) and \(e_2\) respectively.
\end{proposition}

\begin{proof}
    First we note that no power of \(\alpha \gamma^{-1} \beta^{-1}\) or its rotations \(\gamma^{-1} \beta^{-1} \alpha\) and \(\beta^{-1} \alpha \gamma^{-1}\) have a subword in \(X\). By \cref{4subword}, every valid word of length at least four contains a rotation of \(\alpha \gamma^{-1} \beta^{-1}\) or one of their inverses as a subword. An exhaustive search shows that the only valid prefixes and suffixes of some power of these words are those listed in \cref{tab:strings}. The remaining words of length three or less are all contained in the listed strings with index 0, as verified by iterative construction.
\end{proof}

\begin{proposition}\label{bands}
    There is only one band, given by \(w^\ast = \alpha \gamma^{-1} \beta^{-1}\).
\end{proposition}

\begin{proof}
    The only cycle of length one is \(\alpha\), whose second power is in \(X\). Similarly, it can be checked directly that there are no cycles of length two whose powers contain no subwords in \(X\). Thus, no band can be of length less than three. The only band of length three is \(\alpha \gamma^{-1} \beta^{-1}\).

    Let \(n \geq 4\) and suppose \(w = w_1 \dots w_n\) is a band. By \cref{4subword}, there is a rotation of \(\alpha \gamma^{-1} \beta^{-1}\) or its inverse as a subword. Denote the set of rotations of \(\alpha \gamma^{-1} \beta^{-1}\) and \(\beta \gamma \alpha^{-1}\) by \(S\). Assume that the subword \(w_{i-2} w_{i-1} w_{i}\) is in \(S\), and consider the subword \(w_{i-1} w_i w_{i+1} w_{i+2}\). Notationally, we take the index of \(w_k\) mod \(n\), so this will be a subword after rotation. Since this word is a string of length four, it must contain a length three subword in \(S\). This necessarily intersects with \(w_i\), forcing \(w_{i+1} = w_{i-2}\). Applying this repeatedly, we see \(w\) must be a power of \(w_{i-2} w_{i-1} w_i\). Because \(w\) cannot be a power of a smaller cycle, we get \(w^\ast = \alpha \gamma^{-1} \beta^{-1}\) is the only band.
\end{proof}

\begin{theorem}
    The non-projective indecomposable objects of \(\textbf{Ver}_8^+\) are given by the infinite families
    \[\sM{R_i^k}, \qquad i \in \{1, 2, 3\}, k \in \mathbb Z\]
    \[\sM{B^k}, \sM{C_i^k}, \sM{D_i^k}, \sM{E_i^k}, \quad i \in \{1, 2, 3\}, k \geq 0\]
    \[M_{\lambda,n, w^\ast}, \qquad n \geq 1, \lambda \in \mathbbm k^\times.\]
    The simple objects are \(\sM{R_1^0} = \mathbbm 1\)\ and \(\sM{C_1^0}=S_2\).
\end{theorem}

\begin{proof}
    This follows from \cref{strings,bands}.
\end{proof}

\subsection{Auslander--Reiten sequences of \(\cA\)}
To construct the stable AR-quiver of $\cA$ we describe the AR-sequences for strings and bands. The method for constructing AR-sequences of strings relies on the notions of \textit{hooks} and \textit{cohooks}, which are described in \cite[II.5]{Erdmann1990}. We also use the notation of \textit{loc. cit}. Determining the hooks and cohooks relies on the notions of starting/ending on a peak and starting/ending in a deep from~\cite[II.5.1]{Erdmann1990}. Given a string $C$ for $\cA_{S}$ of nonzero length, we find that
\begin{enumerate}
    \item $C$ starts on a peak if and only if it ends with $\gamma\alpha$, $\alpha\beta$, $\beta\gamma$, or $\gamma^{-1}$.
    \item $C$ starts in a deep if and only if it ends with $\beta$, $\gamma^{-1}\beta^{-1}$, $\alpha^{-1}\gamma^{-1}$, or $\beta^{-1}\alpha^{-1}$.
    \item $C$ ends on a peak if and only if it starts with $\gamma$, $\gamma^{-1}\beta^{-1}$, $\beta^{-1}\alpha^{-1}$, or $\alpha^{-1}\gamma^{-1}$.
    \item $C$ ends in a deep if and only if it starts with $\alpha\beta$, $\beta\gamma$, $\gamma\alpha$, or $\beta^{-1}$.
    
\end{enumerate}

The hooks and cohooks are determined by adding maximal length prefixes and suffixes to strings not starting or ending on a peak or deep. For specific details see \cite[II.5.2]{Erdmann1990}. We describe all existing hooks and cohooks in \cref{tab:HookCohook}.

\begin{figure}[h]

\renewcommand{\arraystretch}{1.5} \setlength{\arraycolsep}{2pt}
    \renewcommand{\arraystretch}{1.2}
    \begin{tabular}{|c|@{\hspace{1pt}}|*{9}{c|}}
\hline
\(C\)
& \(R_1^k\)
& \(R_1^{-k}\)
& \(R_2^k\)
& \(R_2^{-k}\)
& \(R_3^k\)
& \(R_3^{-k}\)
& \(R_{1}^{0}\)
& \(R_{2}^{0}\)
& \(R_{3}^{0}\)\\
\hline\hline
\(C_h\)
& \(R_1^{k+1}\)
& \(R_2^{-k}\)
& \(R_2^{k+1}\)
&
& \(R_3^{k+1}\)
& 
& \(R_{1}^{1}\)
& \(R_{2}^{1}\)
& \(R_{3}^{1}\)\\
\hline
\({}_hC\)
& \(R_2^k\)
&
& \(R_3^{k+1}\)
&
&
& 
& \(R_{2}^{0}\)
& \(R_{3}^{1}\)
&\\
\hline
\(C_c\)
&
& \(R_3^{-k}\)
&
&
&
& \(R_2^{-(k+1)}\)
& \(R_{1}^{-1}\)
& \(R_{2}^{-1}\)
&\(R_{3}^{-1}\)\\
\hline
\({}_cC\)
& \(R_3^k\)
& \(R_1^{-(k+1)}\)
&
& \(R_2^{-(k+1)}\)
&
& \(R_3^{-(k+1)}\)
& \(R_{3}^{0}\)
&  
&\(R_{2}^{-1}\)\\
\hline
\end{tabular}

        \[k \geq 1\]

        \bigskip
    \renewcommand{\arraystretch}{1.2}
    \begin{tabular}{|c|@{\hspace{1pt}}|*{10}{c|}}
\hline
\(C\)
& \(B^k\)
& \(C_1^k\, (k \ge 1)\)
& \(C_2^k\)
& \(C_3^k\)
& \(D_1^k\)
& \(D_2^k\)
& \(D_3^k\)
& \(E_1^k\)
& \(E_2^k\)
& \(E_3^k\) \\
\hline\hline
\(C_h\)
& \(B^{k+1}\)
&
&
& \(E_3^{k-1}\, (k \ge 1)\)
&
& \(C_2^k\)
&
& \(D_1^k\)
&
& \\
\hline
\({}_hC\)
&
& \(D_3^k\)
& \(D_1^k\)
&
& \(E_3^k\)
& \(E_1^k\)
&
& \(C_3^{k+1}\)
& \(C_1^{k+1}\)
& \\
\hline
\(C_c\)
&
& \(D_1^k\)
&
& \(D_3^k\)
&
& \(E_2^k\)
& \(E_3^k\)
& \(C_1^{k+1}\)
& \(C_2^{k+1}\)
& \\
\hline
\({}_cC\)
& \(B^{k+1}\)
&
& \(E_3^{k-1}\, (k \ge 1)\)
&
&
& \(C_3^k\)
&
&
& \(D_3^k\)
& \\
\hline
    \end{tabular}
    \[k \geq 0\]
    \captionof{table}{Hooks and Cohooks}
    \label{tab:HookCohook}

\end{figure}

\begin{proposition}\cite[reformulated from II.6.2 and II.6.3]{Erdmann1990} \label{stringARseq}
Let $\Lambda$ be a string algebra and $C$ be a string for $\Lambda$.
\begin{enumerate} 
    \item For any vertex $u$ and arrow $\rho : v \to u$ in the quiver, there is an AR-sequence 
        \begin{equation}\label{eq:S0}
        \qquad 0 \to \tau(\Lambda u/\Lambda\rho) \to X \to \Lambda u/\Lambda \rho \to 0,\tag{$S0$}
        \end{equation}
    where $X$ is the indecomposable module realized by the string $D^{-1}\rho E^{-1}$ with $D$ and $E$ the unique maximal words on non-inverted arrows of \(Q_\cA\) such that $D^{-1}\rho E^{-1}$ is a string.
    \item If ${}_hC$ and $C_h$ exist, then there is an AR-sequence
        \begin{equation}\label{eq:S1}
     \qquad 0 \to \sM{C} \to \sM{{}_hC} \oplus \sM{C_h} \to \sM{{}_hC_h} \to 0. \tag{$S1$}
        \end{equation}
    \item If ${}_cC$, $C_h$ and ${}_{c}C_{h}$ exist, then there is an AR-sequence
        \begin{equation}\label{eq:S2}
        \qquad 0 \to \sM{{}_cC} \to \sM{C} \oplus \sM{{}_cC_h} \to \sM{C_h} \to 0. \tag{$S2$}
        \end{equation}
    \item If $C_c$, ${}_hC$, and ${}_hC_{c}$ exist, then there is an AR-sequence
        \begin{equation}\label{eq:S3}
        \qquad 0 \to \sM{C_c} \to \sM{{}_hC_c} \oplus \sM{C} \to \sM{{}_hC} \to 0.\tag{$S3$}
        \end{equation}
    \item If ${}_cC$ and $C_c$ exist, then there is an AR-sequence
        \begin{equation}\label{eq:S4}
        \qquad 0 \to \sM{{}_cC_c} \to \sM{C_c} \oplus \sM{{}_cC} \to \sM{C} \to 0. \tag{$S4$}
        \end{equation}
\end{enumerate}
These AR-sequences are all the AR-sequences containing string modules.
\end{proposition}

This provides all the AR-sequences for our string algebra $\cA_S$, all of which lift to our algebra $\cA$. But because they differ by projective $\cA$-modules, there is in fact an additional AR-sequence, involving projectives for $\cA$, described in \cite[I.7.7]{Erdmann1990} called the \textit{standard sequence}, which is the only AR-sequence containing the projective module $P$ with simple top $S$;
\[\begin{tikzcd}[ampersand replacement=\&]
	0 \& {\operatorname{rad}P} \& {\operatorname{rad} P/\operatorname{soc} P \oplus P} \& {P/\operatorname{soc} P} \& 0
	\arrow[from=1-1, to=1-2]
	\arrow[from=1-2, to=1-3]
	\arrow[from=1-3, to=1-4]
	\arrow[from=1-4, to=1-5]
\end{tikzcd}.\]

As for bands, from \cite[II.4.3]{Erdmann1990}, for each band word $w$ and $\lambda \in \kk^\times$ there are AR-sequences 
$$0 \to M_{\lambda,n,w} \to M_{\lambda,n-1,w} \oplus M_{\lambda,n+1,w} \to M_{\lambda,n,w} \to 0$$
with \(M_{\lambda, 0, w} = 0\).

\subsection{The Stable Auslander--Reiten Quiver of \texorpdfstring{$\cA $}{text}}

In light of the previous two sections, we may conclude the structure of the AR-quiver for $\cA $.

\begin{theorem}\label{QuiverA}
    The stable AR-quiver of the algebra $\cA $ has the following connected components:

    \begin{enumerate}
        \item infinitely many $1$-tubes, each consisting of band modules $M_{\lambda,n,w^\ast}$ for each fixed $\lambda \in \kk^{\times}$,
        \item a $1$-tube consisting of the string modules $\sM{B^k}$ for each $k \geq 0$,
        \item a $3$-tube consisting of the string modules $\sM{C^k_i}$, $\sM{D^k_i}$ and $\sM{E^k_i}$ for each $k \geq 0$ and $i \in \{1,2,3\}$,
        \item a component of tree type $A_\infty^\infty$ containing all string modules $\sM{R^k_i}$ for each $k \in \mathbb Z$ and $i \in \{1,2,3\}$.
    \end{enumerate}
\end{theorem}

\begin{figure}[h]
    \centering
    {\begin{tikzpicture}
    \node (cont) at (0,2) {\(\vdots\)};
    \node (1) at (0,-0.5) {\(M(B^2)\)};
    \node (2) at (0, -2) {\(M(B^1)\)};
    \node (3) at (0, -3.5) {\(M(B^0)\)};
    \node (0) at (0,1) {\(M(B^3)\)};
    \node (lab) at (0, -4.5) {\(\Xi_{(1:0)}\)};
    
    \draw[->] (-0.1,-3.3) -- (-0.1, -2.2);
    \draw[->] (-0.1,-1.8) -- (-0.1, -0.7);
    \draw[->] (0.1,0.8) -- (0.1, -0.3);
    \draw[->] (0.1, -2.2) -- (0.1,-3.3);
    \draw[->] (0.1, -0.7) -- (0.1,-1.8);
    \draw[->] (-0.1, -0.3) -- (-0.1,0.8);
\end{tikzpicture} \hspace{0.35in}
\begin{tikzpicture}
    \node (cont) at (0,2) {\(\vdots\)};
    \node (0) at (0,1) {\(M_{\lambda,4,w^\ast}\)};
    \node (1) at (0,-0.5) {\(M_{\lambda,3,w^\ast}\)};
    \node (2) at (0, -2) {\(M_{\lambda,2,w^\ast}\)};
    \node (3) at (0, -3.5) {\(M_{\lambda,1,w^\ast}\)};
    \node (lab) at (0, -4.5) {\(\Xi_{(1:\lambda)}\)};

    \draw[->] (-0.1,-3.3) -- (-0.1, -2.2);
    \draw[->] (-0.1,-1.8) -- (-0.1, -0.7);
    \draw[->] (0.1,0.8) -- (0.1, -0.3);
    \draw[->] (0.1, -2.2) -- (0.1,-3.3);
    \draw[->] (0.1, -0.7) -- (0.1,-1.8);
    \draw[->] (-0.1, -0.3) -- (-0.1,0.8);
\end{tikzpicture} \hspace{0.35in}
\begin{tikzpicture}
    \fill[gray!10] (0,1.5) -- (1,0.5) -- (1,-4) -- (0,-3) -- cycle;
    \fill[gray!10] (1,0.5) -- (2,1.5) -- (2,-3) -- (1,-4) -- cycle;

    \node (cont) at (1, 2) {\(\vdots\)};
    
    \node (A-1) at (0,1.5) {\footnotesize\({M(C_1^1)}\)};
    \node (B-1) at (1,0.5) {\footnotesize\(M(C_3^1)\)};
    \node (C-1) at (2,1.5) {\footnotesize \(M(C_2^1)\)};
    
    \node (A0) at (0,0) {\footnotesize \(M(E_1^0)\)};
    \node (B0) at (1,-1) {\footnotesize \(M(E_3^0)\)};
    \node (C0) at (2,0) {\footnotesize \(M(E_2^0)\)};

    \node (A1) at (0,-1.5) {\footnotesize \(M(D_1^0)\)};
    \node (B1) at (1,-2.5) {\footnotesize \(M(D_3^0)\)};
    \node (C1) at (2,-1.5) {\footnotesize \(M(D_2^0)\)};

    \node (A2) at (0,-3) {\footnotesize \(S_2\)};
    \node (B2) at (1,-4) {\footnotesize \(M(C_3^0)\)};
    \node (C2) at (2,-3) {\footnotesize \(M(C_2^0)\)};

    \node (lab) at (1, -4.5) {\(\Xi_{(0:1)}\)};

    \draw[dashed,->] (B-1) -- (A-1);
    \draw[dashed,->] (C-1) -- (B-1);
    \draw[dashed, gray,->] (A-1) -- (C-1);
    
    \draw[dashed,->] (B0) -- (A0);
    \draw[dashed,->] (C0) -- (B0);
    \draw[dashed, gray,->] (A0) -- (C0);
    
    \draw[dashed,->] (B1) -- (A1);
    \draw[dashed,->] (C1) -- (B1);
    \draw[dashed, gray,->] (A1) -- (C1);
    
    \draw[dashed,->] (B2) -- (A2);
    \draw[dashed,->] (C2) -- (B2);
    \draw[dashed, gray,->] (A2) -- (C2);

    \draw[->] (A-1) -- (A0);
    \draw[->] (B-1) -- (B0);
    \draw[->] (C-1) -- (C0);
    
    \draw[->] (A0) -- (A1);
    \draw[->] (B0) -- (B1);
    \draw[->] (C0) -- (C1);

    \draw[->] (A1) -- (A2);
    \draw[->] (B1) -- (B2);
    \draw[->] (C1) -- (C2);

    \draw[->] (0.4,0.1) -- (0.75,0.25);
    \draw[->] (B0) -- (C-1);
    \draw[gray,->] (C0) -- (A-1);

    \draw[->] (0.4,-1.4) -- (0.75,-1.25);
    \draw[->] (B1) -- (C0);
    \draw[gray,->] (C1) -- (A0);

    \draw[->]  (A2) -- (0.75,-2.75);
    \draw[->] (B2) -- (C1);
    \draw[gray, ->] (C2) -- (A1);
\end{tikzpicture} \hspace{0.35in}
\begin{tikzpicture}
    \fill[gray!10] (0,3) -- (4,3) -- (5,2) -- (5,1) -- (4,0) -- (0,0) -- (1,1) -- (1,2) -- cycle;
    
    \node (A0) at (0, 0) {\(\mathbbm 1\)};
    \node (B1) at (2,0) {\footnotesize \(M(R_2^1)\)};
    \node (C3) at (4,0) {\footnotesize \(M(R_3^3)\)};

    \node (C0) at (1, 1)  {\footnotesize \(M(R_3^{0})\)};
    \node (Bn1) at (1,2) {\footnotesize \(M(R_2^{-1})\)};
    \node (An1) at (0,3) {\footnotesize \(M(R_1^{-1})\)};

    \node (A1) at (3,1) {\footnotesize \(M(R_1^1)\)};
    \node (C1) at (3,2) {\footnotesize \(M(R_3^1)\)};
    \node (B0) at (2,3) {\footnotesize \(M(R_2^0)\)};
    
    \node (B2) at (5,1) {\footnotesize \(M(R_2^2)\)};
    \node (A2) at (5,2) {\footnotesize \(M(R_1^2)\)};
    \node (C2) at (4,3) {\footnotesize \(M(R_3^2)\)};

    \node (contleft) at (-0.5, 1.5) {\(\dots\)};
    \node (contright) at (5.5, 1.5) {\(\dots\)};
    \node (label) at (2,-1.5) {\(\Xi_{\mathbbm 1}\)};

    \draw[->] (An1) -- (Bn1);
    \draw[->] (Bn1) -- (C0);
    \draw[->] (C0) -- (A0);
    \draw[gray,->] (An1) -- (A0);

    \draw[->] (B0) -- (C1);
    \draw[->] (C1) -- (A1);
    \draw[->] (A1) -- (B1);
    \draw[gray,->] (B0) -- (B1);

    \draw[->] (C2) -- (A2);
    \draw[->] (A2) -- (B2);
    \draw[->] (B2) -- (C3);
    \draw[gray,->] (C2) -- (C3);

    \draw[->] (Bn1) -- (B0);
    \draw[->] (C0) -- (C1);
    \draw[->] (A0) -- (A1);
    \draw[gray,->] (A0) -- (B0);

    \draw[->] (C1) -- (C2);
    \draw[->] (A1) -- (A2);
    \draw[->] (B1) -- (B2);
    \draw[gray,->] (B1) -- (C2);

    \draw[dashed,->] (B0) -- (An1);
    \draw[dashed,->] (C1) -- (Bn1);
    \draw[dashed,->] (A1) -- (C0);
    \draw[dashed,->] (B1) -- (A0);
    
    \draw[dashed,->] (C2) -- (B0);
    \draw[dashed,->] (A2) -- (C1);
    \draw[dashed,->] (B2) -- (A1);
    \draw[dashed,->] (C3) -- (B1);
\end{tikzpicture}}
    \caption{AR-components}
    \label{fig:ARcomp}
\end{figure}
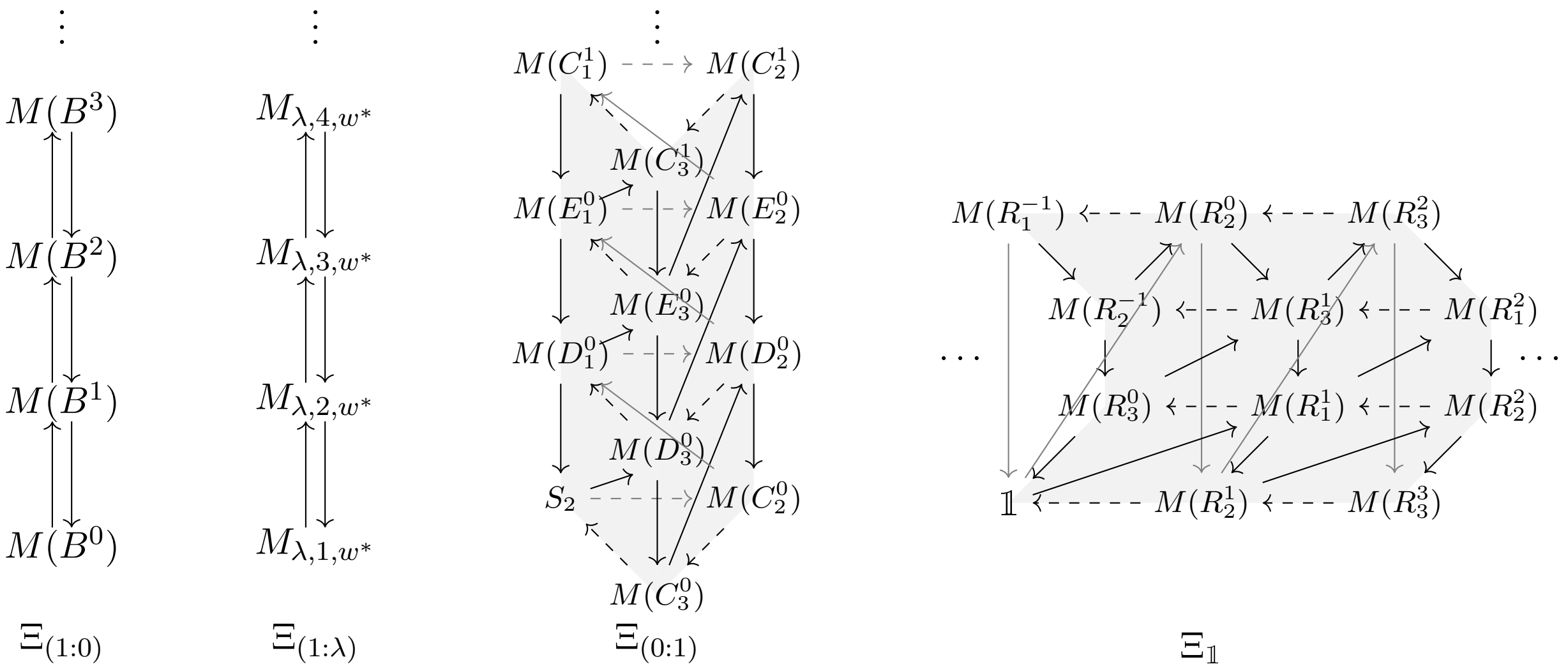

\begin{proof}
The AR-sequences for bands described in \cite[II.4.3]{Erdmann1990} show that for each $\lambda \in \kk^\times$ we have a $1$-tube, which we denote by $\Xi_{(1:\lambda)}$ in \cref{fig:ARcomp}. 

For the family of strings $B^k$ there are AR-sequences for each $k \geq 0$ in~\eqref{eq:S2}. There is also the AR-sequence~\eqref{eq:S0} for the arrow $\alpha$. Indeed, when $u = e_1$ and $\rho = \alpha$, $\cA_S u = P_1/\operatorname{soc}P_1 \cong \sM{\gamma\alpha\gamma^{-1}\beta^{-1}}$ and $\cA_S \rho = \sM{\gamma}$. So $\cA_S u/ \cA_S \rho \cong \sM{\gamma^{-1}\beta^{-1}}$. Moreover,  by \cref{tab:PredSucc} the module $X \cong \sM{\gamma^{-1}\beta^{-1}\alpha\gamma^{-1}\beta^{-1}}$. Since this is an exact sequence with $\sM{\gamma^{-1}\beta^{-1}}$ as the cokernel, the kernel is also $\sM{\gamma^{-1}\beta^{-1}}$. This yields a $1$-tube which we denote by $\Xi_{(1:0)}$ in \cref{fig:ARcomp}.

The strings $C^k_i,D^k_i,E^k_i$ only appear in the AR-sequences of each other. Namely, sequences~\eqref{eq:S1}-\eqref{eq:S4} for $D^k_2$, sequence~\eqref{eq:S3} for $C^k_1$, sequences~\eqref{eq:S3} and~\eqref{eq:S4} for $E^k_2$, and sequences~\eqref{eq:S1} and~\eqref{eq:S3} for $E^k_1$ for each $k \geq 0$. Additionally, there are the sequences~\eqref{eq:S0} for the arrows $\beta$ and $\gamma$. When $u = e_2$ and $\rho = \beta$, $\cA_S e_2 = P_2/\soc{P_2}$ and $\cA_S\rho = \sM{\alpha}$, so $\cA_S e_2/\cA_S\rho \cong S_2$. We know from \cref{tab:PredSucc} the module $X \cong \sM{\beta^{-1}\alpha^{-1}\beta}\cong \sM{\beta^{-1}\alpha\beta}$. Then because the cokernel in the exact sequence is $S_2$, the kernel must be $\sM{\alpha\beta}$. On the other hand, when $u = e_1$ and $\rho = \gamma$, we have $\cA_S\rho = \sM{\beta}$, so $\cA_S u / \cA_S \rho \cong \sM{\gamma\alpha}$. Again, by \cref{tab:PredSucc} the module $X \cong \sM{\gamma\alpha\gamma^{-1}}$. This forces the kernel in the exact sequence to be $S_2$. Finally, the last AR-sequence is one of the standard sequences, with $P=P_2$. Since we are interested in the stable AR-quiver, this sequence reduces to the triangle
$$0 \to M(\gamma \alpha) \to M(\alpha) \to M(\alpha\beta) \to 0$$
in the stable module category for $\cA$. Thus, this yields a $3$-tube which we denote $\Xi_{(0:1)}$ in \cref{fig:ARcomp}.

Lastly, we consider the strings $R^k_i,R^{-k}_i$. For $k \ge 1$, there are AR-sequences~\eqref{eq:S1} and~\eqref{eq:S2} for $R^k_1$, sequences~\eqref{eq:S2} and~\eqref{eq:S4} for $R^{-k}_1$, sequence~\eqref{eq:S4} for $R^{-k}_3$ and sequence~\eqref{eq:S1} for $R^k_2$. Additionally, there is the AR-sequence~\eqref{eq:S1} for $R_{2}^{0}$, the sequence~\eqref{eq:S4} for $R_{3}^{0}$, and sequences~\eqref{eq:S1}-\eqref{eq:S4} for $R_{1}^{0}$. Finally, there is the standard sequence for $P=P_1$ which reduces to 
$$0 \to \sM{R_2^{-1}} \to \sM{R^0_2} \oplus \sM{R^0_3} \to \sM{R^1_3} \to 0$$
in the stable module category for $\cA$. This yields a tree component of type $A^\infty_\infty$ which we denote $\Xi_{\mathbbm{1}}$ in \cref{fig:ARcomp}. This completes the proof.
    
\end{proof}

We finish with a few observations about the AR-components that will be used in the next section to establish their invariance with respect to cohomological support varieties.

\begin{lemma}[Cascade Lemma]\label{Cascade} Let $F: \operatorname{Ob}(\mmod \cA) \to \mathcal{P}$ be a function to a poset $(\mathcal{P},\leq,\vee)$ satisfying the following:

\begin{enumerate}
    \item $F(\Omega^n M) = F(M)$ for \(n \in \mathbb Z\),
    \item $F(M),F(N) \leq F(M \oplus N)$, and
    \item $F(M_i)\leq F(M_j) \vee F(M_k)$ for distinct $i,j,k \in \{1,2,3\}$ whenever $0 \to M_1 \to M_2 \to M_3 \to 0$ is a short exact sequence. 
\end{enumerate}
    Then any indecomposable $\cA $-modules $M,N$ belonging to the same connected component $\Xi_i$ satisfy $F(M)=F(N)$. 
\end{lemma}

\begin{proof}
    We prove that \(F\) is constant on stable AR-components by showing it is consistent across each arrow. Let \(Y \to X\) be an irreducible map between indecomposable objects. There is an \(AR\)-sequence
    \[\tau X \to Y \oplus Y' \to X\]
    so by the assumed properties of \(F\),
    \[F(Y) \leq F(Y \oplus Y') \leq F(\tau X) \vee F(X) = F(X).\]
    By \cite[theorem I.7.4 and theorem I.7.6]{Erdmann1990}, there exists an AR-sequence beginning in \(Y\) with \(X\) a summand of the middle term. Thus the opposite inequality holds via the same argument. Hence, \(F(X) = F(Y)\).
\end{proof}

\begin{lemma}[Stable Cascade Lemma]\label{StabCascade} Let $F: \operatorname{Ob}(\underline{\mmod} \cA) \to \mathcal{P}$ be a function to a poset $(\mathcal{P},\leq,\vee)$ satisfying the following:

\begin{enumerate}
    \item $F(\Omega^n M) = F(M)$ for $n \in \mathbb{Z}$,
    \item $F(M),F(N) \leq F(M \oplus N)$, and
    \item $F(M_i)\leq F(M_j) \vee F(M_k)$ for distinct $i,j,k \in \{1,2,3\}$ whenever $M_1 \to M_2 \to M_3 \to $ is a distinguished triangle. 
\end{enumerate}
    Then for any indecomposable non-projective $\cA $-modules $M,N$ belonging to the same connected component $\Xi_i$, $F(M)=F(N)$. 
\end{lemma}
\begin{proof}
    The short exact sequences used in the proof of \cref{Cascade} pass to distinguished triangles in the stable category. Then the same argument, replacing short exact sequences with their distinguished triangle counterparts, proves the statement.
\end{proof}

The Cascade Lemma allows us to conclude that each element of a single connected component of the AR-quiver generates the same thick subcategory. Consider the lattice of thick subcategories of $\Ver_8^+$, $\operatorname{Thick}(\Ver_8^+)$. This is a poset with partial order given by containment, and the join of two thick subcategories \(\mathcal K\) and \(\mathcal K'\) given by \(\operatorname{thick}(\mathcal K \cup \mathcal K')\). Thick generation $\operatorname{thick(-)}$ satisfies the properties listed in \cref{StabCascade}, giving us the following corollary.

\begin{corollary}
    \label{ThickTubeGen}
    Let $M,N$ be non-projective indecomposable $\cA $-modules lying in the same component $\Xi_i$ of the AR-quiver. They generate the same thick subcategory in the stable category, i.e. $\operatorname{thick}(M)=\operatorname{thick}(N)$.
\end{corollary}

\begin{corollary}\label{TensorCascade} 
    Let $L \in \mmod \cA$ and F a function to a poset as in \cref{Cascade} with \(F\) defined on the stable category (equivalently, \(F(P \oplus X) = F(X)\) for any projective \(P\)). For any two indecomposable $\cA $-modules $M,N$ belonging to the same connected component $\Xi_i$,  $F(M \otimes L) = F(N\otimes L)$.
\end{corollary}
\begin{proof}
    Recall that $-\otimes-$ is biexact, so $-\otimes L$ is exact for any $L \in \mmod \cA$. Then applying $-\otimes L$ to the short exact sequences appearing in the proof of \cref{Cascade} yields short exact sequences. Then the same argument applies to the new short exact sequences.
\end{proof}

\section{Cohomological Support}\label{sec:cohomological_support}

\subsection{Topology of the Cohomology Ring of \(\cA\)}

The graded endomorphism ring of the unit of $\mmod \cA$ was computed in \cite[5.2.3]{BensonEtingof2019}, \cite[Introduction, after Conjecture 1.3]{BensonEtingof2022}, see also \cite[Example 3.3]{BensonEtingof2022} to be the graded algebra

$$\h^*(\Ver_{8}^{+}) \coloneqq \text{Ext}^*_{\mmod\cA}(\mathbbm{1},\mathbbm{1}) = \frac{\kk[x,y,z]}{(y^2-xz)}; \quad |x| = 1, |y| = 2, |z| = 3.$$

The computation in \cite{BensonEtingof2022} relies on Magma; for completeness and an explicit description of the generators, we provide a computation in Appendix B (\cref{appendixB}). The generators $x,y,z$ of $\h^*(\Ver_{8}^{+})$ are represented by maps to the unit from projectives in its resolution. In degree 1, we have $x = (0 \quad\epsilon)^T \in \Hom_\cA (P_2 \oplus P_1,\mathbbm{1})$. In degree 2, \(y = (\epsilon\quad 0)^T \in \Hom_\cA(P_1 \oplus P_1, \mathbbm 1)\). Lastly in degree 3, \(z = (\epsilon \quad 0 \quad 0)^T \in \Hom_\cA(P_1^{\oplus 3}, \mathbbm 1)\). The computation of these maps, their relations, and the projective resolution of the unit are contained in Appendix B. 

 To understand the topology of $\Proj \h^*(\Ver_{8}^{+})$, we need to employ some routine results on weighted projective spaces. We refer to \cite{Hosgood2020} for such machinery.

\begin{definition}
    Given a graded ring $R = \bigoplus_{i \in \mathbb{N}}R_i$ and $d \in \mathbbm{N}$, we define the \textit{d-th truncation of R} to be the subring below:
    $$R^{(d)} = \bigoplus_{\substack{i \in \mathbbm{N}}}R_{di}$$
    $R^{(d)}$ is then a graded ring with grading given by $i$, i.e. an element of degree $di$ in $R$ has degree $i$ in $R^{(d)}$.
\end{definition}

\begin{fact}
If $R$ is a graded ring and $d \in \mathbbm{N}$, then 
$$\operatorname{Proj}R \cong \operatorname{Proj} R^{(d)}$$
\end{fact}
For a proof of this fact, see \cite[4.3.3]{Hosgood2020}. 

\begin{proposition}\label{prop:ProjIsP1}
$\operatorname{Proj}\h^*(\Ver_{8}^{+})$ is homeomorphic to $\mathbbm{P}^1_\kk$.
\end{proposition}
\begin{proof}
For concision, we write $R := \h^*(\Ver_{8}^{+})$. Recall that $$R= \kk[x,y,z]/(y^2-xz) \quad \text{where} \quad |x| =1,\;|y| = 2,\;|z| = 3.$$
We then have that $\operatorname{Proj}R$ sits within the weighted projective space $\mathbb{P}_\kk(1,2,3)$.

By \cite[Thm 4.3.9]{Hosgood2020}, we may straighten out $\Proj R$ (i.e. identify $\Proj R$ as a subvariety of $\mathbb{P}^N$ for some $N \in \mathbb{N}$) by finding an integer $d$ such that $R^{(d)}$ is generated in degree 1 of $R^{(d)}$, i.e. generated by $R_d$. It is routine to check that we may select $6$ for our $d$, yielding
$$R^{(6)} = \frac{\kk[x^6,x^4y, x^2 y^2,y^3,z^2,x^3z,xyz]}{(y^2-xz) \cap R^{(6)}},$$
which we can rewrite as
$$\frac{\kk[x^6,x^4y,x^2y^2,y^3,z^2]}{(y^2-xz) \cap R^{(6)}}.$$

As $R^{(6)}$ is generated by five elements in degree 1, we can construct a surjection $\kk[a,b,c,d,e] \to R^{(6)}$ where $a \mapsto x^6$, $b \mapsto x^4y$, and so on. The kernel of this map is the ideal
$$I = (d^2+ce,cd+be,bd+ae,c^2+ae,bc+ad,b^2+ac).$$
This yields an isomorphism of graded rings
$$R^{(6)} \cong \frac{\kk[a,b,c,d,e]}{I},$$
where $|a|=|b|=|c|=|d|=|e|=1$. We now have an isomorphism between $\Proj R^{(6)}$ and $\mathcal{Z}(I) \subset \mathbb{P}^4_\kk$. Finally, we can simply observe that $\mathcal{Z}(I)$ is the image of the embedding $\mathbb{P}^1_\kk \to \mathbb{P}^4_\kk$ given by $(s:t) \mapsto (s^4:s^3t:s^2t^2:st^3:t^4)$. Therefore, $\mathbb{P}_\kk^1$ is homeomorphic to $\Proj R^{(6)}$, which, in turn, is homeomorphic to $\Proj R$.
\end{proof}

\begin{lemma}\label{PrimesInCohom}
    The homogeneous prime ideals of $\h^*(\Ver_{8}^{+})$ not containing the irrelevant ideal are the following:

    \begin{itemize}
        \item $\fp_{\lambda} = (y-\lambda x^2,z-\lambda xy)$ for $\lambda \in \kk$,
        \item $\fp_{\infty} = (x,y)$, and
        \item $\fp_{(0)} = (0)$.
    \end{itemize}
\end{lemma}

\begin{proof}
Each of the ideals listed above is prime, as $\h^*(\Ver_{8}^{+})$ itself is an integral domain, and the two quotients below are also integral domains.  
 $$\h^*(\Ver_{8}^{+})/\fp_\lambda \cong \kk[x] \qquad \h^*(\Ver_{8}^{+})/\fp_\infty \cong \kk[z]$$
To see that these are all the relevant homogeneous primes, recall that the relevant homogeneous primes are in bijection with the irreducible subvarieties of $\Proj\h^*(\Ver_{8}^{+})$, which is itself isomorphic to $\mathbb{P}^1_\kk$ by \cref{prop:ProjIsP1}. Since the only irreducible proper subvarieties of $\mathbb{P}^1_\kk$ are its points, the non-minimal homogeneous primes are therefore in bijection with the points of $\Proj(\h^*(\Ver_{8}^{+}))$. In (weighted) projective coordinates, one can see by inspection that the point $(0:0:1)$ corresponds to $\fp_\infty$, and that any other point is of the form $(1:\lambda: \lambda^2)$ with $\lambda \in \kk$, which in turn can be seen to correspond to $\fp_\lambda$ by the projective Nullstellensatz.

\end{proof}
\subsection{Support for Finite Tensor Categories}
We summarize some important properties of support adapted from \cite{BIK08}, \cite{BIK11}, \cite{Balmerspecspecpsec}, and \cite{BerghPlavnikWitherspoon2024}.

\begin{definition}{\cite[Definition~3.2]{Balmerspecspecpsec}}
            Let $\mathcal{T}$ be a finite tensor category, and $\underline{\mathcal{T}}$ its corresponding stable category. We define the \textit{cohomology ring of $\underline{\mathcal{T}}$} to be $$R^*_{\underline{\mathcal{T}}} := \bigoplus_{i\geq 0} \underline{\text{Hom}}_{\mathcal{T}}(\Omega^i\mathbbm{1},\mathbbm{1}).$$
            Note that the definition in \cite{Balmerspecspecpsec} uses the entire Tate cohomology ring \(\underline{\End}_\mathcal T^\ast(\mathbbm 1)\) and works with \(\Spec^h(R_{\underline{\mathcal{T}}}^\ast)\). For our purposes, we will be working with \(\Proj(R_{\underline{\mathcal T}}^\ast)\) and hence \(\underline{\End}_{\mathcal T}^{\geq 0}(\mathbbm 1)\) as in \cite{NakanoVashawYakimov2024}.
\end{definition}

        As in the classical sense, the tensor product in $\underline{\mathcal{T}}$ induces a homomorphism 
        $$R^*_{\underline{\mathcal{T}}} \xrightarrow{\varphi_M} \bigoplus_{i\geq 0} \underline{\text{Hom}}_{\mathcal{T}}(M,\Omega^iM) = \underline{\operatorname{Hom}}^*_{\mathcal{T}}(M)$$
        making $\underline{\operatorname{Hom}}^*_{\mathcal{T}}(M)$ both a left and right module over $R^*_{\underline{\mathcal{T}}}$ given by $\phi_M$ followed by Yoneda composition.

        \begin{definition}[\cite[1.5]{NakanoVashawYakimov2024} \cite[2.6(2)]{BerghPlavnikWitherspoon2024}]
        We say a finite tensor category $\mathcal{T}$ satisfies the \textit{finite generation condition} (fg) if $R^*_{\underline{\mathcal{T}}}$ is Noetherian and for all $M \in \underline{\mathcal{T}}$, $\underline{\operatorname{End}}^*_\mathcal{T}(M)$ is a finitely generated $R^*_{\underline{\mathcal{T}}}$ module. In addition, we say $\mathcal{T}$ satisfies the \textit{weak finite generation condition} (wfg) if for all $M \in \underline{\mathcal{T}}$, $\underline{\operatorname{End}}^*_\mathcal{T}(M)$ is a finitely generated $R^*_{\underline{\mathcal{T}}}$ module. 

        \end{definition}

        \begin{remark}
            In \cite{BerghPlavnikWitherspoon2024} when studying $\mathcal{T}$, there is an analogue of (fg) called the \textit{finiteness condition} (\textbf{Fg}) and only requires finite generation of $R_{\underline{\mathcal{T}}}^\ast$ rather than Noetherian. When working over a field, the Hilbert basis theorem guarantees the two definitions coincide.
        \end{remark}
        
\begin{proposition} The stable category $\underline{\Ver_{8}^+}$ has  cohomology ring $$R^*_{\underline{\Ver_{8}^+}} \cong \h^*({\Ver_{8}^+}).$$ 
Moreover, $\underline{\Ver_{8}^+}$ satisfies (fg) and therefore (wfg).
    
\end{proposition}

\begin{proof}
    Recall that if $\mathcal{T}$ is Frobenius, then in the stable category $\underline{\mathcal{T}}$ we have the canonical isomorphism 

    $$\bigoplus_{i \geq 0} \underline{\operatorname{Hom}}_{\mathcal{T}}(\Omega^i A, B) \cong \bigoplus_{i \geq 0} \operatorname{Ext}^i_{\mathcal{T}}(A,B)$$

    for all objects $A,B \in \mathcal{T}$. Then because $\Ver_{8}^+$ is a finite tensor category,

    $$R^*_{\underline{\Ver_{8}^+}} = \bigoplus_{i \geq 0} \underline{\operatorname{Hom}}_{\Ver_{8}^+}(\Omega^i\mathbbm{1}, \mathbbm{1}) \cong \bigoplus_{i \geq 0} \operatorname{Ext}^i_{\Ver_{8}^+}(\mathbbm{1},\mathbbm{1}) = \h^*(\Ver_{8}^+)$$

    As for (fg), \cite[5.2.3]{BensonEtingof2019} shows $\h^*(\Ver_{8}^+)$ is a quotient of a weighted polynomial algebra over a field and so $R^*_{\underline{\Ver}_{8}^+}$ is therefore Noetherian. Also, \cite[Theorem 1.4]{BensonEtingof2022} shows that for any $X \in \Ver_{8}^+$, the module $\operatorname{Ext}^*_{\Ver_{8}^+}(\mathbbm{1},X)$ is finitely generated over this algebra. Then in particular, $\operatorname{Ext}^*_{\Ver_{8}^+}(\mathbbm{1},X \otimes X^*) \cong \Ext^*_{\Ver_{8}^+}(X,X)$ is finitely generated over $\h^*(\Ver_{8}^+)$.

    \end{proof}
    We have a notion of cohomological support for objects in \(\underline{\Ver}_8^+\), explored in \cite{BIK08} and \cite{BIK11}. In the next section we compute this support on our AR-components. We outline some properties in \cref{SuppProps} and \cref{ConeTensor} which will be of use, particularly in understanding the action of the tensor product on our AR-components.
\begin{definition}{\cite[Theorem~5.5]{BIK08}}
            We define the \textit{cohomological support} of $\mathcal{T}$ to be the map $\VV: \underline{\mathcal{T}} \to \operatorname{cl}( \operatorname{Proj}\h^*(\mathcal{T}))$ given by
            
            $$\VV(M) = \left\{\fp \in \operatorname{Proj} R^*_\mathcal{T}: \fp \supseteq \operatorname{Ann}_{R^*_\mathcal{T}}(\underline{\operatorname{End}}_{\mathcal{T}}^\ast(M))\right\}.$$
        \end{definition}

        We now assemble some properties of this support. Most are direct from \cite{BIK08}, but we are careful given our use of \(\Proj\) rather than \(\Spec^h\).

\begin{proposition}\label{SuppProps}
        For every finite symmetric tensor category $\mathcal{T}$ which is Noetherian (in the sense of \cite[Section~5.1]{BIK11}), the central support $\VV$ of its stable category \(\underline{\mathcal T}\) satisfies the following properties. 

        \begin{enumerate}
            \item $\VV(X) = \emptyset$ if and only if \(X = 0\), and $\VV(\mathbbm{1}) = \operatorname{Proj} R^*_{\underline{\mathcal{T}}}$;
            \item $\VV(M \oplus N) = \VV(M) \cup \VV(N)$ for all $M,N \in \underline{\mathcal{T}}$;
            \item $\VV(\Omega^{-1} M) = \VV(M)$ for all $M \in \underline{\mathcal{T}}$;
            \item If $M_1 \to M_2 \to M_3 \to \Omega^{-1} M_1$ is a distinguished triangle, then $\VV(M_1) \subseteq \VV(M_2) \cup \VV(M_3)$;
            \item $\VV(M \otimes N) \subseteq \VV(M) \cap \VV(N)$ for all $M,N \in \underline{\mathcal{T}}.$
        \end{enumerate}
    \end{proposition}

    \begin{proof}

            Direct from the definition, \(\VV(\mathbbm 1) = \operatorname{Proj} R_{\mathcal T}^\ast\) and \(\mathcal V(0) = \emptyset\). For the converse, the Noetherian condition ensures we satisfy \textbf{Fg}. Let \(I(M) =\operatorname{Ann}_{R_{\underline{\mathcal T}}^\ast}(\underline{\End}_\mathcal T^\ast(M))\). Assume that the only homogeneous prime ideal containing \(I(M)\) is the irrelevant ideal \(\mathfrak m_0\). Then \(\sqrt{I(M)} = \mathfrak m_0\), so the Krull dimension of \(R_{\underline{\mathcal T}}^\ast/I(M)\) is 0. By \cite[Corollary 4.2]{BerghPlavnikWitherspoon2021}, \(M\) is projective if and only if \(R_{\underline{\mathcal T}}^\ast/I(M)\)  has Krull dimension 0. Hence \(M = 0\).

            The proof of \textit{(2)} is direct from \cite[Corollary~6.6]{BIK08}. \cite[Proposition~5.1]{BIK08} gives \textit{(3)} and \textit{(4)}. It remains to show the weak tensor product property.

            Let \(M, N \in \underline{\mathcal T}\). Note that the action of \(R_{\underline{\mathcal T}}^\ast\) on \(\End_{\underline{\mathcal T}}^\ast(M \otimes N)\) decomposes naturally as
            \[\End_{\underline{\mathcal T}}^\ast(\mathbbm 1) \xrightarrow{\varphi_M} \End_{\underline{\mathcal T}}^\ast(M) \xrightarrow{-\otimes N}\End_{\underline{\mathcal T}}^\ast(M \otimes N)\]
Thus, \(\operatorname{Ann}_{R_{\underline{\mathcal T}}}(\End_{\underline{\mathcal T}}^\ast(M)) \subseteq \operatorname{Ann}_{R_{\underline{\mathcal T}}}(\End_{\underline{\mathcal T}}^\ast(M \otimes N))\). Hence, \(\mathcal V(M \otimes N) \subseteq \mathcal V(M)\), and by symmetry, \(\mathcal V(M \otimes N) \subseteq \mathcal V(M) \cap \mathcal V(N)\).
    \end{proof}

    \begin{corollary}\label{SuppThick}
        Let \(S\) be a subset of objects in \(\underline{\mathcal T}\). For all \(N \in \operatorname{thick}(S)\), we have \(\VV(N) \subseteq \bigcup_{M \in S} \VV(M)\).
    \end{corollary}
    \begin{proof}
        This follows directly from \cref{SuppProps} \textit{(2) - (4)}.
    \end{proof}

For homogeneous elements $g \in R^*_{\underline{\mathcal{T}}}$, we denote by $\mathcal{Z}(g)$ the Zariski closed subset of $\operatorname{Spec}^h R^*_{\underline{\mathcal{T}}}$.

\begin{definition} \cite[Definition~5.10.]{BIK08}
    Let \(r\) be a homogeneous element in \(\Ext^\ast(\mathbbm 1, \mathbbm 1)\) of degree \(d\). For any \(X \in \underline{\mathcal T}\), we define its \textit{Koszul object} \(X//r\) to be the object fitting into the exact triangle
    \[X \xrightarrow{r} \Omega^{-d} X \to X//r \to \Omega^{-1} X.\]
\end{definition}
\begin{remark}
    Observe that \(X//r \cong \mathbbm 1//r \otimes X\).
\end{remark}

\begin{proposition}\cite[Lemma~2.6]{BIK11} \label{ConeTensor}
    Let \(M\) be an object of \(\underline{\mathcal{T}}\) and \(r : \mathbbm 1 \to \Omega^{-d} \mathbbm 1\) a homogeneous element of \(R_{\underline{\mathcal T}}^\ast\). Then \(\mathcal V(M//r) = Z(r) \cap \mathcal V(M)\), except possibly at the unique maximal homogeneous ideal \(\mathfrak m\) of \(R_{\underline{\mathcal T}}^\ast\).
\end{proposition}
\begin{remark}
    Rather than the Koszul object defined as above, throughout we will use the \textit{Carlson's \(L_f\)-module} as in \cite[before Theorem~2.7]{BerghPlavnikWitherspoon2024} for \(f : \Omega^d \mathbbm 1 \to \mathbbm 1\) defined by \(L_f = \ker f\). The two notions agree up to shifts due to the isomorphism 
    $$\operatorname{Ext}_{\Ver_{8}^+}^i(\mathbbm{1},\mathbbm{1}) \cong \underline{\operatorname{Hom}}_{\Ver_{8}^+}(\Omega^i\mathbbm{1}, \mathbbm{1}) \cong \underline{\operatorname{Hom}}_{\Ver_{8}^+}(\mathbbm{1}, \Omega^{-i}\mathbbm{1})$$
    in the stable category.
    For a map $f: \Omega^{i}\mathbbm{1} \to \mathbbm{1}$, applying $\Omega^{-i}$ to the triangle
    $$L_f \to \Omega^i \mathbbm{1} \xrightarrow{f} \mathbbm{1} \to \Omega^{-1}L_f$$
    yields   
    $$\Omega^{-i}L_f \to \mathbbm{1} \xrightarrow{\Omega^{-i} f} \Omega^{-i} \mathbbm{1} \to \Omega^{-(i+1)}L_f.$$
    Dimension shift gives 
    $$\mathbbm{1} \xrightarrow{\Omega^{-i} f} \Omega^{-i}\mathbbm{1} \to \Omega^{-(i+1)}L_f \to \Omega^{-1}\mathbbm 1.$$
    That is, $\operatorname{cone}\left( \Omega^{-i} f \right) \cong \Omega^{-(i+1)}L_f$, and by \cref{SuppProps}(3), the two share the same cohomological support. So although our choice of Carlson objects may not be isomorphic, they share the property stated in \cref{ConeTensor}. 
\end{remark}
    
\subsection{Support Varieties of Indecomposable \texorpdfstring{$\cA $}{text}-modules}

To determine the cohomological support of the modules of \(\cA\), we first compute point modules for each nonzero prime ideal by taking tensors of carefully chosen cones. We compute these in the lemmas below and show that each point module is contained in a separate AR-component. \Cref{StabCascade} extends this support to the entire component, as shown in \cref{CompSupp}.

\begin{lemma}\label{ConeSupp}
    For all $\lambda \in \kk$, let $f_\lambda = y-\lambda x^2$ and $g_\lambda = z-\lambda xy$. Then 
    $$\VV(L_{f_\lambda} \otimes L_{g_\lambda}) = \{\fp_\lambda\}, \qquad \VV(L_x) = \{\fp_\infty\}.$$ 
\end{lemma}

\begin{proof}
    From \cref{ConeTensor} and taking $M = \mathbbm{1}$, $\VV(L_\zeta) = \mathcal{Z}(\zeta)$ for all homogeneous $\zeta\in \h^*(\Ver_{8}^{+})$, so
    \[
    \VV(L_{f_\lambda} \otimes L_{g_\lambda})
    = \mathcal{Z}(f_\lambda)\cap \mathcal{Z}(g_\lambda)
    = \mathcal{Z}((f_\lambda,g_\lambda))
    = \mathcal{Z}(\fp_\lambda)
    = \{\fp_\lambda\}.
    \]
    The first equality follows from \cref{ConeTensor} and the fourth from \cref{PrimesInCohom}.
    
      On the other hand, since $\mathcal{Z}(x) = \mathcal{Z}(\sqrt{(x)})$, it suffices to determine the primes containing $\sqrt{(x)}$. We have $y^2 = x z \in (x)$, so $y \in \sqrt{(x)}$, and since $(x) \subseteq (x,y)$ a prime ideal, $\sqrt{(x)}=(x,y)$. Thus,
    $$\VV(L_x) = \mathcal{Z}((x,y))=\mathcal{Z}(\fp_\infty)=\{\fp_\infty\}.$$
    
\end{proof}

\begin{lemma}\label{ExpCones}
    We have $L_x = \sM{\beta^{-1}\alpha\beta}$, $L_{f_\lambda} = S_2 \oplus M_{\lambda,1,w^\ast}$, when $\lambda \neq 0$, and $L_{f_0} = S_2 \oplus \sM{\gamma^{-1}\beta^{-1}}$.
\end{lemma}

\begin{proof}
    Recall from \cref{SyzOnetwo} that $\varepsilon$ has kernel $\sM{\gamma^{-1}\beta^{-1}\alpha\beta}$. Restricting \(x = (0, \epsilon) : P_2 \oplus P_1 \to \mathbbm 1\), the map $\overline{x}: \Omega\mathbbm{1} \to \mathbbm{1}$ has kernel $\sM{\beta^{-1}\alpha\beta}$.\\

    Recall $\hat x^2 = (0 \quad \epsilon)^T, \hat y=(\epsilon \quad 0)^T: P_1 \oplus P_1 \to \mathbbm{1}$. Because $\Omega^2\mathbbm{1} = \operatorname{im}d_2$ and 
    $$d_2((e_1 \quad0)) = (\alpha\beta+\beta\gamma), \quad d_2((0 \quad e_1)) =  \alpha,$$
writing these as basis vectors $x_4 = \alpha\beta + \beta\gamma$ and $x_1=\alpha$ we have 
\[\begin{tikzcd}[ampersand replacement=\&]
	{x_1} \& {x_2} \& {x_3} \& {x_4} \& {x_5}
	\arrow["\gamma", from=1-1, to=1-2]
	\arrow["\beta", from=1-2, to=1-3]
	\arrow["\alpha"', from=1-4, to=1-3]
	\arrow["\gamma", from=1-4, to=1-5]
\end{tikzcd}\]
where $x_2 = \gamma\alpha$, $x_3 = \beta\gamma\alpha = \alpha\beta\gamma$ and $x_5 = \gamma\alpha\beta$. Now, $\ker(f_\lambda)$ has basis $\{x_2,x_3,x_1+\lambda x_4,x_5\}$. Take

$$z_1 = x_5, \quad z_2 = x_1+\lambda x_4,\quad  z_3 = x_2+\lambda x_5, \quad z_4 = x_3$$
so that $\text{span}_\kk( z_1) \cong S_2$, $\text{span}_\kk( z_2,z_3,z_4) \cong M_{\lambda,1,w^\ast}$, and $\ker(y-\lambda x^2) = S_2 \oplus M_{\lambda,1,w^\ast}$. Indeed, $z_1$ lies in the image of $\gamma$, so $e_2\cdot z_1 = e_2\gamma x_4\neq 0$, while $e_1\cdot z_1 = e_1\gamma x_4 = 0$. As for the second summand,
    $$\alpha\cdot z_2 = \lambda \alpha x_4 = \lambda x_3 = \lambda z_4$$

    $$\beta\cdot z_3 = \beta x_2 + \lambda \beta x_5 = x_3 = z_4$$

    $$\gamma \cdot z_2 = \gamma x_1 + \lambda\gamma x_4 = x_2 + \lambda x_5 = z_3.$$

    Finally, $\ker(y) = \langle x_1,x_2,x_3,x_5\rangle $, so $\text{span}_\kk (x_5)\cong S_2$ for the same reason as before. Furthermore, 
    $$\beta \cdot x_2 = x_3, \qquad \gamma x_1 = x_2$$
    and $\alpha$ is zero on every basis vector, so $\text{span}_\kk( x_1,x_2,x_3)\cong \sM{\gamma^{-1}\beta^{-1}}$ and $L_{f_0} = S_2\oplus\sM{\gamma^{-1}\beta^{-1}}$.
\end{proof}

Combining the previous two lemmas, the Cascade Lemma extends the support of our point modules to their entire connected component. The modules in the unit component are supported everywhere.

\begin{theorem}\label{CompSupp}
        Let $M,N$ be two non-projective indecomposable $\cA $-modules. Then $\VV(M)=\VV(N)$ if and only if $M,N$ belong to the same connected component of the AR quiver. Moreover,

    $$\VV(M) = 
     \begin{cases}
        \{\fp_\lambda\}, & M \in \Xi_{(1:\lambda)}\\
        \{\fp_0\}, & M \in \Xi_{(1:0)}\\
        \{\fp_\infty\}, & M \in \Xi_{(0:1)}\\
        \operatorname{Proj} \h^*(\Ver_{8}^{+}), & M \in \Xi_{\mathbbm 1}
    \end{cases}$$
\end{theorem}

\begin{proof}

Let $\mathcal{X}_{cl}(\operatorname{Proj}\h^*(\Ver_{8}^{+})) $ be the collection of  closed subsets of $\operatorname{Proj}\h^*(\Ver_{8}^{+})$ so that \\
$\left(\mathcal{X}_{cl}(\operatorname{Proj}\h^*(\Ver_{8}^{+})),\subseteq,\cup\right)$ is a poset. By \cref{SuppProps}, \[\VV(-)~:~\operatorname{Ob}(\mmod\cA) \to \mathcal{X}_{cl}(\operatorname{Proj}\h^*(\Ver_{8}^{+}))\] is a function satisfying the properties listed in \cref{StabCascade}. Hence, for any two non-projective indecomposable $M,N$ belonging to the same connected component, $\VV(M)=\VV(N)$. Note that this means all string modules $\sM{R^k_i}$ in $\Xi_\mathbbm{1}$ have support \(\operatorname{Proj}\h^\ast(\Ver_8^+)\) by \cref{SuppProps} (1), since this connected component contains the monoidal unit $\mathbbm{1}$.

It follows now, by \cref{ConeSupp} and \cref{ExpCones}, that the string modules $\sM{C_i^k}$, $\sM{D_i^k}$, and $\sM{E_i^k}$ have support $$\VV(M) = \VV(M(\beta^{-1}\alpha\beta)) =\VV(L_x) = \{\fp_\infty\}.$$ 
 In particular, $\VV(S_2)=\{\fp_\infty\}$. By \cite[corollary 6.4]{BerghPlavnikWitherspoon2021}, $\VV(M_{\lambda,1,w^\ast})$ is connected, and in $\mathbb{P}^1_\kk$, the only nonempty connected closed subsets are singletons and the entire space. We cannot have $\mathcal{V}(M_{\lambda,1,w^\ast}) = \mathbb{P}^1_k$, otherwise $Z(f_\lambda) = \mathbb{P}^1_\kk$. Thus, $\VV(M_{\lambda,1,w^\ast})$ is a singleton. When $\lambda \neq 0$, \cref{ExpCones} tells us  $\VV(L_{f_\lambda}) = \VV(S_2)\cup \VV(M_{\lambda,1,w^\ast}) = \{\fp_\infty,\fq\}$ and $\VV(L_{f_\lambda}) \cap \VV(L_{g_\lambda}) =\VV(L_{f_\lambda} \otimes L_{g_\lambda}) = \{\fp_\lambda\} \subseteq \VV(L_{f_\lambda})$. So we must have $\fq=\fp_\lambda.$ In a similar way, we may conclude that $\VV(\gamma^{-1}\beta^{-1})=\{\fp_0\}$. This gives the other direction, namely, for two non-projective indecomposables $M,N$ belonging to different connected components, $\VV(M)\neq\VV(N)$.
    
\end{proof}

From this classification follow several important properties about the cohomological support of \(\Ver_8^+\) outlined in the corollaries below. These properties will allow us to determine the support on tensor products in the next section.

\begin{corollary}\label{ThickGenComp}
    Let $M,N$ be two non-projective indecomposable $\cA $-modules. Then $\operatorname{thick}(M) = \operatorname{thick}(N)$ if and only if $M$ and $N$ are in the same connected component of the AR-quiver. As a consequence, the proper thick subcategories of \(\underline{\Ver_8^+}\) are in order-preserving bijection with subsets of the set of non-unit AR-components.
\end{corollary}

\begin{proof}
     Let \(M\) and \(N\) be non-projective indecomposable \(\cA\)-modules. From \cref{ThickTubeGen} we know that if \(M\) and \(N\) lie in the same connected component of the AR-quiver, then \(\operatorname{thick}(M) = \operatorname{thick}(N)\). Assume that they lie in different connected components. By \cref{CompSupp} they have different cohomological support, and hence one of \(M\), \(N\) is not contained in the thick subcategory generated by the other.

     Similarly we obtain a bijection between the powerset of \(\{\Xi_{(a:b)} \ | \ (a:b) \in \mathbb P_{\kk}^1\}\) and the proper thick subcategories of \(\underline{\Ver_8^+}\). We have a map in one direction given by \(\operatorname{thick}(-)\) of the union of components:
     \[\Phi \colon\left\{\Xi_i\right\}_{i \in I} \mapsto \operatorname{thick}(\bigcup_{i \in I} \Xi_i).\]
     In the other direction, we claim that every proper thick subcategory has indecomposable objects given by unions of non-unit AR-components. First observe that if the thick subcategory contains an indecomposable object, it must contain its whole AR-component by \cref{ThickTubeGen}. Additionally, the unit generates the Carlson objects \(L_{f_\lambda}\) and \(L_x\) with indecomposable summands in each tube, so any thick subcategory containing \(\mathbbm 1\) is all of \(\underline{\Ver_8^+}\). Denote this assignment from a thick subcategory to the set of AR-components that it contains by \(\Psi\). Clearly, \(\Phi \circ \Psi\) is the identity on thick subcategories. Now consider \(\Psi \circ \Phi\). For any subset \(S = \{\Xi_i\}_{i \in I}\) we observe that, by \cref{SuppThick}, if \(M \in \Phi(S)\) is indecomposable, then \(\VV(M) \subseteq \{\mathfrak p_i\}_{i \in I}\). This is only possible if \(M \in \Xi_i\) for some \(i \in I\). Thus, \(\Psi(\Phi(S)) = S\) and we obtain a bijection. Note that \(\Phi\) and \(\Psi\) both preserve inclusions, so this is indeed an order preserving bijection.
\end{proof}

\begin{corollary}\label{TensorTubeSep}
    If $M$ and $N$ are indecomposable $\cA $-modules belonging to different tubes, then $M\otimes N$ is projective.
\end{corollary}
\begin{proof} By \cref{SuppProps} and \cref{CompSupp},
$$\VV(M\otimes N) \subseteq \VV(M)\cap \VV(N) = \emptyset.$$

Thus $M\otimes N$ is projective by \cref{SuppProps} \textit{(1)}.
\end{proof}

\begin{corollary}\label{NonzeroSupp}
    Let $M,N$ be indecomposable modules lying in tubes. If $\VV(M\otimes N)\neq \emptyset$ , then $\VV(M \otimes N) = \VV(M)=\VV(N)$.
\end{corollary}

\begin{proof}
    By \cref{SuppProps} $\VV(M\otimes N)\neq \emptyset$ if and only if $M\otimes N$ is not projective. Combine this with the contrapositive of \cref{TensorTubeSep} and \cref{CompSupp}.
\end{proof}

\begin{corollary}\label{cor:nicethings}
    Let \(M\) be any object in \(\underline{\Ver}_8^+\). Then
    \begin{enumerate}
        \item \((0) \in \mathcal V(M)\) if and only if \(M\) contains a summand in \(\Xi_\mathbbm 1\), and
        \item \(\mathcal V(M)\) is a finite set of primes if and only if \(M\) contains no summand in \(\Xi_\mathbbm 1\).
    \end{enumerate}
\end{corollary}

\begin{proof}
    Let \(M = \bigoplus_i M_i\) for \(M_i\) indecomposable. The support of \(M\) is the union of the supports of each \(M_i\). Thus \(\mathcal V(M)\) contains \((0)\) if and only if \((0) \in \mathcal V(M_i)\) for some \(i\). From \cref{CompSupp}, \(\mathcal V(M)\) contains \((0)\) if and only if \(M_i \in \Xi_{\mathbbm 1}\). If \(M\) contains a summand in \(\Xi_\mathbbm 1\), its support contains infinitely many primes. Otherwise, \(\mathcal V(M)\) is a finite union of sets containing one prime, and is hence finite.
\end{proof}

\subsection{The Tensor Product Property}

Using the information about support obtained in the previous subsection, we can now prove that the tensor product property holds for \(\underline{\Ver}_8^+\), determining the action of the tensor product on all connected components of the stable AR-quiver. We first prove the property on periodic indecomposable modules, contained in the tube components. Adapting the work in \cite{BerghPlavnikWitherspoon2024}, we extend this to all objects in the category.

\begin{proposition}\label{thm:PeriodicSupport}
    Let \(M\) and \(N\) be indecomposable periodic \(\mathcal A\)-modules. Then \(\mathcal V(M \otimes N) = \mathcal V(M) \cap \mathcal V(N)\).
\end{proposition}

\begin{proof}
    
    By \cref{TensorTubeSep} it suffices to show that the property holds for any two indecomposable modules $M,N$ lying in the same tube. By \cref{TensorCascade}, it further suffices to show that for each tube there exists $M$,  lying in it, such that $\VV(M \otimes X)=\VV(X)$ for all \(X\) in the same tube.

    \Cref{TensorTubeSep} guarantees that $S_2 \otimes M_{\lambda,n,w^\ast}$ is projective, so
    \begin{align*}\VV(M_{\lambda,1,w^\ast} \otimes M_{\lambda,n,w^\ast}) &= \VV(L_{f_\lambda} \otimes M_{\lambda,n,w^\ast})\\ &= \left(\VV(S_2) \cup \VV(M_{\lambda,1,w^\ast}) \right)\cap \VV(M_{\lambda,n,w^\ast})\\&= \{\fp_\lambda\}\end{align*}
    using the support described in \cref{CompSupp}. In the same way, if $X = \sM{B^k}$ for some $k \geq 0$,
    $$\VV(\sM{\gamma^{-1}\beta^{-1}}\otimes X) = \VV(L_{f_0}\otimes X) = \{\fp_0, \fp_\infty\}\cap \VV(X) = \{\fp_0\}.$$
    Finally, if $X= \sM{C_i^k},\sM{D_i^k},\sM{E_i^k}$ for some $i \in \{1,2,3\}$ and $k \geq 0$, then
    $$\VV(S_2 \otimes X) = \VV(L_x\otimes X) = \VV(L_x)\cap \VV(X) = \{\fp_\infty\}.$$
\end{proof}

\begin{theorem}\label{thm:FullSupport}
    The cohomological support $(\operatorname{Proj}\h^*(\Ver_{8}^{+}),\VV(-))$ satisfies the tensor product property. In particular, it is a support datum in the sense of \cite[Definition~3.1]{Balmer2005Spectrum}.
\end{theorem}

\begin{proof}
    By \cref{thm:PeriodicSupport} equality holds on indecomposable periodic modules. It remains to show the same for tensors between a periodic and a non-periodic indecomposable, and between two non-periodic indecomposables. Suppose \(M\) is a non-periodic indecomposable module. \Cref{CompSupp} indicates that \(\mathcal V(M) = \Proj \h^*(\Ver_8^+)\). Let \(X\) be any \(\mathcal A\)-module. We will show that \(\mathcal V(X \otimes M) = \mathcal V(X) \cap \mathcal V(M) = \mathcal V(X)\) by an adaptation of the proofs of theorems 3.4 and 3.5 of \cite{BerghPlavnikWitherspoon2024}.

    For each nonzero \(\mathfrak p\) in \(\Proj \h^*(\Ver_8^+)\), choose a nonzero homogeneous element \(\zeta_\mathfrak p \in \mathfrak p\). Take the Carlson module \(L_{\zeta_\mathfrak p}\) fitting in the exact sequence
    \[0 \to L_{\zeta_\mathfrak p} \to \Omega^n(\mathbbm 1) \to \mathbbm 1 \to 0\]
    where \(n = \deg \zeta_\mathfrak p\). We can tensor with \(-\otimes M\) to obtain the exact sequence
    \[0 \to L_{\zeta_\mathfrak p} \otimes M \to \Omega^n(M) \oplus Q_{\mathfrak p} \to M \to 0\]
    for some projective object \(Q_\mathfrak p\). For ease of notation, denote \(W(\mathfrak p) = L_{\zeta_\mathfrak p} \otimes M\). The support of \(W(\mathfrak p)\) contains \(\mathfrak p\), since \(\mathcal V (W(\mathfrak p)) = \mathcal V(L_{\zeta_\mathfrak p}) \cap \mathcal V(M)\) by \cref{ConeTensor}. Additionally, \(\mathcal V(L_{\zeta_\mathfrak p}) = \mathcal Z(\zeta_\mathfrak p)\) does not contain (0), so neither does \(W(\mathfrak p)\). By \cref{cor:nicethings}, \(W(\mathfrak p)\) is a direct sum of periodic indecomposables. For each \(\mathfrak p\), tensor the above exact sequence on the left by \(X \otimes -\), giving the exact sequence
    \[0 \to X \otimes (W(\mathfrak p)) \to \Omega^n(X \otimes M) \oplus P_\mathfrak p \to X \otimes M \to 0\]
    for some projective \(P_\mathfrak p\).

    Case 1: Suppose \(X\) is a sum of periodic indecomposable modules. Because \(W(\mathfrak p)\) is a sum of periodic indecomposables as well, the tensor product property holds for these by \cref{thm:PeriodicSupport}. Thus \(\mathcal V(X \otimes W(\mathfrak p)) = \mathcal V(X) \cap \mathcal V(W(\mathfrak p))\). Additionally, the exact sequence above means that
    \[\mathcal V(X) \cap \mathcal V(W(\mathfrak p)) = \mathcal V(X \otimes W(\mathfrak p)) \subseteq \mathcal V(X \otimes M). \]
    
    Note that by construction, \(\mathcal V(M) = \left( \bigcup_{\mathfrak p} \mathcal V(W(\mathfrak p))\right) \cup \{(0)\}\). Thus we have
    \begin{align*}
        \mathcal V(X) \cap \mathcal V(M) &= \mathcal V(X) \cap \left( \bigcup_{\mathfrak p} \mathcal V(W(\mathfrak p)) \cup \{(0)\} \right) \\
        &= \bigcup_\mathfrak p \bigg(\mathcal V(X) \cap \mathcal V(W(\mathfrak p))\bigg) \cup (\mathcal V(X) \cap \{(0)\}) \\
        &\subseteq \mathcal V(X \otimes M).
    \end{align*}

    Case 2: Suppose \(X\) contains a summand in \(\Xi_\mathbbm 1\). Case 1 proves that the tensor product property holds for any two objects when one of them is the sum of periodic indecomposables. Since \(W(\mathfrak p)\) is a sum of periodic indecomposables, \(\mathcal V(X \otimes W(\mathfrak p)) = \mathcal V(X) \cap \mathcal V(W(\mathfrak p))\), which in turn is contained in \(\mathcal V(X \otimes M)\). As before, we get
    \begin{align*}
        \mathcal V(X) \cap \mathcal V(M) &= \mathcal V(X) \cap \left( \bigcup_{\mathfrak p} \mathcal V(W(\mathfrak p)) \cup \{(0)\} \right) \\
        &= \bigcup_{\mathfrak p} \bigg(\mathcal V(X) \cap \mathcal V(W(\mathfrak p))\bigg) \cup (\mathcal V(X) \cap \{(0)\}) \\
        &\subseteq \mathcal V(X \otimes M) \cup \{(0)\}.
    \end{align*}
    Because \(X\) and \(M\) are both supported at all of \(\Proj(H^\ast(\Ver_8^+))\), \[\mathcal V(X \otimes M) \cup \{0\} = \Proj(H^\ast(\Ver_8^+)).\] Thus \(\mathcal V(X \otimes M)\) contains an infinite number of primes. By \cref{cor:nicethings} \(X \otimes M\) must contain an indecomposable in \(\Xi_\mathbbm 1\), and we have \(\mathcal V(X) \cap \mathcal V(M) = \mathcal V(X \otimes M)\).
    
\end{proof}

\section{Balmer Spectrum}\label{sec:balmer_spectrum}

Now that we understand our thick subcategories and their cohomological support, we can directly compute the Balmer spectrum and show the comparison map is a homeomorphism. As described in the previous section, the closed points of \(\Proj(\Ext_{\cA }^*(\Unit, \Unit))\) are given by \((y - \lambda x^2, z - \lambda x y)\) for all \(\lambda \in \kk\) and \((x, y)\). Each non-unit AR-component corresponds to a distinct one of these ideals, with every indecomposable module in this component having support at exactly this point. For convenience, we will denote the AR-component with support at the prime ideal \(\fp \) by \(\Xi_\fp \).

According to \cite[Corollary 8.1.2]{NakanoVashawYakimov2024}, because \(\underline{\Ver}_8^+\) satisfies weak finite generation by \cite[Theorem 1.4]{BensonEtingof2022} and \((\operatorname{Proj}(\h^*(\Ver_{8}^{+})), \mathcal V)\) is a support datum by \cref{thm:FullSupport}, there is a right inverse \(\eta : \operatorname{Proj}(\h^*(\Ver_{8}^{+})) \to \operatorname{Spc}(\underline{\Ver}_8^+)\) to the comparison map \(\rho : \operatorname{Spc}(\underline{\Ver}_8^+) \to \operatorname{Proj}(\h^*(\Ver_{8}^{+}))\) given by
\[\eta(\fp ) = \{M \in \underline{\Ver}_8^+ \ | \ \fp  \not\in \mathcal V(M)\}.\]
Our computations of support yield the following lemma.

\begin{lemma} \label{points}
    The prime ideals of \(\underline{\Ver}_8^+\) are exactly \(\mathcal P_{0} = \operatorname{thick}(\bigcup_{\fp } \Xi_\fp )\) and \(\mathcal P_{\fp }\) for each \(\fp \), where
    \[\mathcal P_{\fp } \defeq \operatorname{thick}\hspace{-0.1cm}\left(\bigcup_{\fp ' \not= \fp } \Xi_{\fp '}\right).\]
\end{lemma}

\begin{proof}
    By our computations in \cref{CompSupp}, for each nonzero \(\fp \) in \(\operatorname{Proj}(\h^*(\Ver_{8}^{+}))\), the right inverse \(\eta\) assigns the prime tensor ideal
    \[\eta(\fp ) = \operatorname{thick}\hspace{-0.1cm}\left( \bigcup_{\fp ' \not= \fp } \Xi_{\fp '} \right).\]
    Each \(\mathcal P_\fp \) is a prime tensor ideal, as follows from the definition of \(\eta\) in \cite[Section 8.1]{NakanoVashawYakimov2024} and the proof in \cite[Theorem 4.5.1]{NakanoVashawYakimovMilen2022}. Similarly, \(\eta((0)) = \operatorname{thick}(\bigcup_{\fp } \Xi_\fp )\) is a prime tensor ideal corresponding to the generic point.

    Now we prove that \(\mathcal P_0\) and \(\{\mathcal P_\fp \}\) encompass all possible prime ideals in \(\underline{\Ver}_8^+\). Assume \(\mathcal I\) is a proper thick tensor ideal, and consider its indecomposable objects. The thickness assumption implies these must be a union of some subset of the AR-components. The unit object generates the entire category, so \(\mathcal I\) must not include the unit component. Assume there are at least two distinct non-unit AR-components \(\Xi_\fp \) and \(\Xi_{\fp '}\) not included in \(\mathcal I\). Let \(M \in \Xi_\fp \) and \(N \in \Xi_{\fp '}\). From \cref{TensorTubeSep}, we know that \(M \otimes N\) is projective. Hence, \(M \otimes N \in \mathcal I\), but \(M, N \not\in \mathcal I\). Thus \(\mathcal I\) is not a prime tensor ideal.
\end{proof}

\begin{theorem}\label{thm:balmer_homeo}
    The comparison map \(\rho : \operatorname{Spc}(\underline{\Ver}_8^+) \to \operatorname{Proj}(\h^*(\Ver_{8}^{+} )) \cong \mathbb P_\kk^1\) is a homeomorphism.
\end{theorem}

\begin{proof}
    \Cref{points} says the prime tensor ideals in the image of \(\eta\) encompass all prime ideals in \(\underline{\Ver}_8^+\). As a result, \(\eta\) and thus \(\rho\) are bijections. By combining \cref{thm:FullSupport} and \cite[Corollary 2.8]{Lau2023}, we see that $\rho$ is not just a bijection, but a homeomorphism. Indeed, one can examine the topological structure explicitly and observe this homeomorphism directly.
\end{proof}

\begin{theorem}
The tensor embedding $\Ver_8^+ \hookrightarrow \Ver_8$ induces a homeomorphism between $\spc(\underline{\Ver_8})$ and $\spc(\underline{\Ver}_8^+)$. 
\end{theorem}
\begin{proof}
By \cite[corollary 1.8]{Balmer2018}, the morphism $\spc(\underline{\Ver}_8) \to \spc(\underline{\Ver}_8^+)$ is surjective, and that every prime thick tensor ideal $\mathcal{P} \in \spc(\sver_8^+)$ is a contraction of a prime thick tensor ideal in $\spc(\sver_8)$, so it remains to show injectivity and that the map is open; however, it is straightforward to check that the map is open, so we will just show injectivity.

From \cite[theorem 2.1 (ix)]{BensonEtingof2019}, we have that, as an abelian category, $\Ver_{8}$ decomposes into blocks as below:
\begin{equation}\label{eqn:ver8-decomp}
	\Ver_{8} \cong \Ver_{8}^+ \oplus \Ver_{4}^+ \oplus \mathbf{Vec}.
\end{equation}
Under the functor $\mathcal{T}_{3,2} \hookrightarrow \Ver_8$, $\Ver_8^+$ contains the images of $T_6$ and $T_4$, while $\Ver^+_4$ and $\mathbf{Vec}$ contain the images of $T_5$ and $T_3$ respectively. As we are interested in $\spc(\underline{\Ver}_8)$, and because all objects of $\mathbf{Vec}$ become trivial after passing to the stable module category, we only need to look at what occurs in $\Ver_8^+ \oplus \Ver_4^+$. Additionally, the decomposition above shows that every thick subcategory $\mathcal{C}$ of $\sver_8$ decomposes additively as $\mathcal{C} \cong \mathcal{I} \oplus \mathcal{J}$ where $\mathcal{I} \in \operatorname{Thick}(\sver_8^+)$ and $\mathcal{J} \in \operatorname{Thick}(\sver_4^+)$.

From \cite{BensonEtingof2019}, we also know that $\Ver_4^+$ has a single non-projective indecomposable object, and that it is simple. In accordance with \cite[section 5.2.4.]{BensonEtingof2019}, we refer to the image of the unique simple object of $\Ver_4^+$ in the above block decomposition of $\Ver_8$ as $V_2$. In particular, $V_2$ lies in its own stable AR-component within the AR-quiver for $\Ver_8$, and $V_2$ has no non-trivial extensions with any other indecomposable non-projective objects of $\Ver_8$. Therefore, given the decomposition of $\sver_8$ above, this means that any thick subcategory of $\sver_8$ is additively equivalent to either $\mathcal{I} \oplus \operatorname{thick}(0)$ or $\mathcal{I} \oplus \operatorname{thick}(V_2)$, where $\mathcal{I}$ is a thick tensor ideal of  $\sver_8^+$.

From \cite[section 5.2.4.]{BensonEtingof2019}, $V_2 \otimes V_2$ is isomorphic to the string module $M(\gamma^{-1} \beta^{-1})$. For brevity, denote $M\coloneqq M(\gamma^{-1} \beta^{-1})$ for the remainder of the proof. We then have $\langle M \rangle^{\otimes} \subseteq \langle V_2 \rangle^{\otimes}$. On the other hand, from \cite[remark 4.56]{BensonEtingofOstrik2023}, we have that $M \otimes V_2$ must land within $\Ver^-_8$, where $\Ver_{8}^-$ is the additive subcategory of $\Ver_8$ generated by the images of tilting modules of odd highest weight. 
This forces $M \otimes V_2 = V_2^{\otimes 3}$ to be projective or land within $\langle V_2 \rangle^{\otimes}$. If the former is true, then $V_2^{\otimes 3}$ must be trivial in $\underline{\Ver}_8$, but $V_2$ is not itself projective, so by rigidity of $\underline{\Ver}_8$ it must be that $V_2^{\otimes 3}$ is not projective. Therefore, \(M \otimes V_2 \in \operatorname{add}(V_2)\), so $\langle M \rangle^{\otimes} = \langle V_2 \rangle^{\otimes}$.

Let $\mathcal{P},\mathcal{P'} \in \spc(\underline{\Ver}_8)$ and let them both map to the same prime tensor ideal $\mathcal{Q} \in \spc(\underline{\Ver}_8^+)$. Suppose that $\mathcal{P}$ and $\mathcal{P}'$ are distinct. Given the additive decomposition explained above, we can see that the only possible difference between $\mathcal{P}$ and $\mathcal{P}'$ would be that one contains $V_2$ and the other does not, so without loss of generality, $\mathcal{P} \cong \mathcal{Q}$ and $ \mathcal{P}'\cong \mathcal{Q} \oplus \operatorname{thick}(V_2)$. But we know that $\langle M \rangle^{\otimes} = \langle V_2 \rangle^{\otimes}$, so if $\mathcal{P}'$ contracts to $\mathcal{Q}$ it must be that $M \in \mathcal{Q}$, but then $M \in \mathcal{P}$, which causes $V_2 \in \mathcal{P}$, which is a contradiction. Therefore, $\mathcal{P} = \mathcal{P}'$, so $\spc(\underline{\Ver}_8) \to \spc(\underline{\Ver}_8^+)$ is injective.
\end{proof}

\section{The Klein Four Group as a Corner Subalgebra}\label{sec:klein_four}

We consider the Klein four group $V_4 = (\ZZ/2\ZZ)^{\times 2} = \langle g,h \ | \ g^2=h^2=e, gh=hg\rangle$ over an algebraically closed field of characteristic $2$. In this case the group algebra is isomorphic to $\kk[s,t]/(s^2,t^2)$ under the identification $s = g-1$ and $t=h-1$. We provide a heuristic alternative to our computations for \(\Ver_8^+\) by comparison to the Klein four group. In particular, we describe how their thick subcategories and support compare.

\subsection{Review of Klein four}
 The Gabriel quiver of $\kk V_4$ is the quiver 
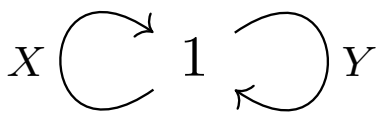
\[\begin{tikzcd}[ampersand replacement=\&]
	1
	\arrow["Y", from=1-1, to=1-1, loop, in=325, out=35, distance=10mm]
	\arrow["X", from=1-1, to=1-1, loop, in=145, out=215, distance=10mm]
\end{tikzcd}\]
with relations $J = (X^2,Y^2,XY-YX)$ as in \cite{Erdmann1990}. Indeed, this makes $\kk V_4$ special biserial, therefore of tame representation type, and the non-projective indecomposable modules are strings and bands. \cite[II.7.4]{Erdmann1990} describes the non-projective indecomposable modules and the stable AR-quiver of the Klein four. The non-projective indecomposables are
\begin{enumerate}
    \item The bands $M_{\lambda,n,b}$ with $b=XY^{-1}, \ n \in \mathbb{N}$ and $\lambda \in \kk^\times$;
    
    \item Strings of the form (for $k\geq 0$)
    \begin{enumerate}
        \item $(YX^{-1})^kY$;
        \item $(XY^{-1})^kX$;
        \item $(XY^{-1})^k$;
        \item $(Y^{-1}X)^k$.
        
    \end{enumerate}
    \end{enumerate}

The stable AR-quiver is given by
\begin{enumerate}
    \item Infinitely many $1$-tubes of bands $M_{\lambda,n,b}$ parameterized by the $\lambda \in \kk^\times$ which we will denote \(\Theta_{(1:\lambda)}\),
    \item A 1-tube consisting of the string modules $M((YX^{-1})^kY)$ denoted \(\Theta_{(1:0)}\),
    \item A 1-tube consisting of the string modules $\sM{(XY^{-1})^kX}$ denoted \(\Theta_{(0:1)}\), and
    \item The tree component of type $\tilde{A}_{1,2}$ consisting of the string modules $M((XY^{-1})^k)$ and $M((X^{-1}Y)^k)$ denoted \(\Theta_{\mathbbm 1}\).
\end{enumerate}

Over an algebraically closed field $\kk$ of characteristic $2$, the cohomology ring of $\kk V_4$ is $H^*(V_4,\kk) \cong k[u,v]$ with both $u$ and $v$ in degree 1. The projective variety is then $\operatorname{Proj} H^*(V_4,\kk) \cong \mathbb{P}^1_\kk$. The support varieties for $\kk V_4$-modules are given in \cite{BensonRC1,BensonRC2} as follows
\renewcommand{\arraystretch}{1.75} \setlength{\arraycolsep}{12pt}
    \[\VV(M) = \left\{  \begin{array}{ccc}
        \emptyset & M \text{ projective }\\
        (1:\lambda) & M \in \Theta_{(1:\lambda)}, \ \lambda \in \kk ^\times\\
        (1:0) & M \in \Theta_{(1:0)}\\
        (0:1) & M \in \Theta_{(0:1)}\\
        \mathbb{P}_k^1 & M \in \Theta_{\mathbbm 1}
        
    \end{array}\right. \]

\subsection{Klein Four as a Subalgebra}
There is a natural inclusion of the Klein four algebra to our algebra $\cA$ given by 
$$s \mapsto \alpha \qquad t \mapsto \beta\gamma.$$
The image of this map is the subalgebra $\cB  := e_1\cA e_1 \subseteq \cA $. For each idempotent $e$, there are natural functors 

$$\mmod\cA \xtofrom[ T_e,L_e] {\enspace \text{res}_e \enspace } \mmod\cB$$
$$\operatorname{res}_{e} = e(-), \qquad \operatorname{T}_{e}(-) = \cA e\otimes_{\cB }(-), \qquad \operatorname{L}_e=\operatorname{Hom}_\cB (-,\cA e)$$
which have many useful functorial properties \cite[Theorem I.6.8]{AssemSkowronskiSimson2006}. In fact, there is a recollement

$$\mmod \cA/\cA e \cA 
\xtofrom[p,q] {\enspace i \enspace }
\mmod\cA \xtofrom[ T_e,L_e] {\enspace \text{res}_e \enspace } \mmod\cB$$

\begin{lemma}\label{resonbands} \label{resonstrings} Restriction behaves the following way on the indecomposable modules of $\cA$
\begin{enumerate} 
    \item $\text{res}_{e_1}(M_{\lambda,n,w^\ast}) = M_{\lambda,n,b}$ for every $n \geq 1$ and $\lambda \in k^\times$

    \item When $M$ is a string module, $\operatorname{res}_{e_1}M$ is the string where each occurrence of the subwords $\alpha$ is replaced with $X$ and $\gamma^{-1}\beta^{-1}$ is replaced with $Y^{-1}$ while deleting remaining letters.

    \item We have $\operatorname{res}_{e_1}(P_2) = M(X)$ a string module, and $\operatorname{res}_{e_1}(P_1) = \cB $ as a module over itself.
\end{enumerate}
\end{lemma}

So the restriction functor $\operatorname{res}_{e_1}$ induces a bijection on the AR components of $\cA $ and $\cB $ given by $\operatorname{res}_{e_1}(\Xi_{(a : b)}) = e_1\Xi_{(a:b)} = \{e_1M \ | \ M \in \Xi_{(a:b)}\} = \Theta_{(a:b)}$ and similarly for the identity components. Denote this bijection by $\varpi: \{\Xi_\ast\} \to \{\Theta_\ast\}$. It is important to note that this does not induce a functor on the stable category, rather $\varpi$ is only a bijection on the indices of our components.

\subsection{Comparison of Klein Four and \texorpdfstring{$\Ver_{8}^+ $}{text}}

Restriction gives a bijection between the lattices of thick subcategories of the stable categories of \(\Ver_8^+\) and \(\mmod \cB\).

\begin{theorem}\label{thm:lattice-iso}
    There is a lattice isomorphism
    \[\operatorname{Thick}(\Ver_8^+) \leftrightarrow \operatorname{Thick}(\underline{\mmod}\cB)\]

    given by the mutually inverse maps

    $$\Phi: \mathcal{K} \mapsto \operatorname{thick} \left(\bigcup_{ \Xi_i\subseteq \mathcal{K}} \varpi(\Xi_{i})\right) \qquad \Psi: \mathcal{S} \mapsto \operatorname{thick}\left( \bigcup_{ \Theta_j\subseteq \mathcal{S}} \varpi^{-1}(\Theta_j)\right).$$
\end{theorem}

\begin{proof}
    The map \(\varpi\) gives a bijection on AR-components. \Cref{ThickGenComp} gives a bijection between proper thick subcategories of \(\underline{\Ver_8^+}\) and sets of non-unit AR-components. A similar argument gives the same bijection for thick subcategories of \(\underline{\mmod} \cB\). Combining these gives a bijection between thick subcategories of the two categories.
\end{proof}

The exact functor $\text{res}_{e_1}: \mmod\cA \to \mmod\cB$ induces natural maps of $\text{Ext}$ groups. Then for the cohomology rings $\h^*(\Ver_{8}^{+} )$ and $\h^*(\mmod \cB)$ we have an algebra map $\varphi: \h^*(\Ver_{8}^{+}) \to \h^*(\mmod \cB )$. This is indeed an algebra map, as the exactness of $\text{res}_{e_1}$ will take an extension $\zeta \in \h^*(\Ver_{8}^{+})$ to an extension $e_1(\zeta) \in \h^*(\mmod \cB )$. The Yoneda product in the cohomology rings is therefore preserved and $\varphi$ is a graded algebra homomorphism.

To understand what $\varphi$ does explicitly, we use the identification of homogeneous elements of degree $n$ in $\h^*(\Ver_{8}^{+})$ with representatives in $\text{Hom}(P_n,\mathbbm{1})$ for appropriate $n$ as in \cref{cohomA}. Consider the projective resolutions $P_\bullet$ and $Q_\bullet$ of the units $\mathbbm{1}_\cA $ and $\mathbbm{1}_\cB $ respectively. Then $\text{res}_{e_1}$ takes the resolution $P_\bullet \to \mathbbm{1}_\cA $ to an exact sequence ${e_1}(P_\bullet) \to {e_1}(\mathbbm{1}) = \mathbbm{1}_\cB $, which will not be a projective resolution. Because $Q_\bullet$ is a projective resolution we obtain a chain map $h: Q_\bullet \to e_1(P_\bullet)$ by lifting the identity map on $\mathbbm{1}_\cB $. Thus, for a homogeneous element $\xi \in \h^*(\Ver_{8}^{+})$ of degree $n$, $\varphi(\xi) = \operatorname{res}_{e_1}(\xi)\circ h_n: Q_n \to \mathbbm{1}$. 

\begin{proposition}\label{prop:lift-id}
    There is a lift $h: Q_\bullet \to e_1(P_\bullet)$ of the identity map $\text{id}_{\mathbbm{1}_\cB }$ such that 
    \small{
    $$h_0 = \begin{pmatrix}
        \operatorname{id}_{\cB}
    \end{pmatrix}, 
    \quad 
    h_1 = \begin{pmatrix}
        \beta & 0\\ 0 & \operatorname{id}_\cB 
    \end{pmatrix}, 
    \qquad 
    h_2 = \begin{pmatrix}
        0 & 0 \\ \operatorname{id}_\cB  & 0\\ 0 & \operatorname{id}_\cB 
    \end{pmatrix},$$

    $$
    h_3 = \begin{pmatrix}
        0 & 0 & 0 \\ \operatorname{id}_\cB  & 0 & 0\\ 0 & \operatorname{id}_\cB  & 0\\
        0 & 0 & \operatorname{id}_\cB 
    \end{pmatrix}, \ \text{ and } \
    h_4 = \begin{pmatrix}
        0 & 0 & 0 & 0\\
        \beta & 0 & 0 & 0\\
        0 & \operatorname{id}_{\cB} & 0 & 0\\
        0 & 0 & \operatorname{id}_{\cB} & 0\\
        0 & 0 & 0 & \operatorname{id}_{\cB}
    \end{pmatrix}
    $$}

    where the maps are defined by multiplication on the right. 
\end{proposition}

\begin{proof}
It can easily be checked that $h_{i}\circ \partial_{i+1} = \operatorname{res}_{e_1}(d_{i+1}) \circ h_{i+1}$ for $i = 0,1,2,3$.
\end{proof}

Applying these lifts to the generators of $\h^*(\Ver_{8}^{+})$, computed in \cref{cohomgens}, yields a morphism $\varphi:\h^*(\Ver_{8}^+) \to \h^*(\mmod\cB)$, which in turn yields a morphism of projective schemes.

\begin{proposition} 
    There is a homeomorphism $\operatorname{Proj}\h^*(\mmod\cB) \xrightarrow{\simeq} \operatorname{Proj}\h^*(\Ver_{8}^{+}).$
\end{proposition}

\begin{proof}

Recall $\h^*(\Ver_{8}^{+}) = \tfrac{\kk[x,y,z]}{(y^2-xz)}$ with $|x|=1$, $|y| = 2$, $|z|=3$, and $\h^*(\mmod\cB)=\kk[u,v]$ where $|u|=|v|=1$. For brevity, we write $R =\h^*(\Ver_{8}^{+})$ and $S = \h^*(\mmod\cB)$. Using \cref{prop:lift-id} and \cref{cohomgens}, one can check that the morphism $\varphi: R \to S$ sends $x \mapsto u$, $y \mapsto uv$ and $z \mapsto uv^2$. By \cite[Exercise II.2.14]{Hartshorne}, $\varphi$ induces a morphism
\[
	\Proj S \setminus \mathcal{Z}(\varphi(R^+)) \to \Proj R
\] 
Note that, $\varphi(R^+) = (u)$, so $\Proj S \setminus \mathcal{Z}(\varphi(R^+)) \cong \PP_\kk^1 \setminus \{(0:1)\}$. Also, recall from \cref{prop:ProjIsP1} that
\[
	\Proj R \cong \Proj\left(\frac{\kk[a,b,c,d,e]}{I}\right),
\]
where $I = \left(d^2+ce,cd+be,bd+ae,c^2+ae,bc+ad,b^2+ac\right)$.

Therefore, $\varphi$ induces 
\[
	g:\PP_\kk^1 \setminus \{(0:1)\} \to \Proj R \xrightarrow{\sim} \Proj\left(\frac{\kk[a,b,c,d,e]}{I}\right).
\] 
In coordinates, $g$ is given by  
\[
	(1:\lambda) \mapsto (1:\lambda:\lambda^2) \mapsto (1: \lambda: \lambda^2: \lambda^3: \lambda^4).
\]
By \cite[Proposition I.6.8]{Hartshorne}, $g$ can be extended uniquely to a morphism $\overline{g}: \PP_\kk^1 \to \Proj\left(\frac{\kk[a,b,c,d,e]}{I}\right)$, where $g = \overline{g}$ on $\PP_\kk^1 \setminus \{(0:1)\}$, and $\overline{g}(0:1) = (0:0:0:0:1)$, which corresponds to $(0:0:1)$ in $\Proj R$. Therefore, 
\[
	\overline{g}(s:t) = (s^4:s^3t:s^2t^2:s t^3:t^4),
\]
which is the homeomorphism from $\PP_\kk^1$ into $\Proj\left(\frac{\kk[a,b,c,d,e]}{I}\right)$ used in \cref{prop:ProjIsP1}. Mapping back into $\Proj R$, we get a homeomorphism $\overline{f}: \Proj S \to \Proj R$.

\end{proof}

\begin{remark}
    Unfortunately, it is not generally true that the diagram 
    \[\scalebox{0.8}{\begin{tikzcd}[ampersand replacement=\&]
	{\h^*(\Ver_{8}^{+})} \&\& {\operatorname{Ext}^*_\cA (M,M)} \\
	{\h^*(\cB)} \&\& {\operatorname{Ext}^*_{\mmod \cB} (\operatorname{res}_{e_1}(M),\operatorname{res}_{e_1}(M))}
	\arrow["{\psi_M}", from=1-1, to=1-3]
	\arrow["\varphi"', from=1-1, to=2-1]
	\arrow["{\operatorname{res}_{e_1}^*}", from=1-3, to=2-3]
	\arrow["{\phi_{\operatorname{res}_{e_1}(M)}}", from=2-1, to=2-3]
\end{tikzcd}}\]
commutes. So we cannot conclude that $$\varphi^{-1}(\operatorname{Ann}_\cB (\operatorname{Ext}_\cB ^*(e_1M,e_1M))) \subseteq \operatorname{Ann}_\cA (\operatorname{Ext}_\cA ^*(M,M)),$$ let alone conclude they are equal. A better understanding of the tensor product in $\Ver_8^+$ and a similar argument as in the group algebra case may allow for such a comparison. See \cite[5.8]{BensonRC2} for further details.
\end{remark}

\section{Appendix A}\label{appendixA}

In what follows we will go through the calculations necessary to represent $\cA := \cA_{3,2}^{+}$ as a path algebra over a quiver with relations. As mentioned in \cref{AlgConstruct}, we will use the machinery and terminology in \cite{TubbenhauerWedrich2021} to accomplish this; furthermore, we will be doing this without restating all of the relevant definitions of \emph{loc. cit.}, as they are numerous and rather involved.

As described in \cref{AlgConstruct}, we realize $\cA$ as the opposite of a subalgebra of the augmented path algebra $\mathtt{Z}_p$ where $p=2$. Specifically, 
\[
	(\e_4+\e_6)\mathtt{Z}_2(\e_4+\e_6) \cong \End_{\Tilt}(T_4 \oplus T_6) \cong \mathcal{A}^{\text{op}}.
\]
The generators of $\mathtt{Z}_2$ are of the form $\e_{v-1}$, $\Up{S}\e_{v[S]-1}$, and $\Down{S}\e_{v-1}$, where $v \in \mathbb{N}$ and $S$ varies over so-called \emph{down-admissible} subsets of $v$; see \cite[definition 2.8, theorem 3.2]{TubbenhauerWedrich2021}.

We will now set about determining a basis for $(\e_4+\e_6)\mathtt{Z}_2(\e_4+\e_6)$.
\begin{proposition}\label{ABasis}
    The algebra $\cA$ is $10$-dimensional as a $\kk$-vector space. 
\end{proposition}

\begin{proof}
    By \cite[lemma 3.20]{TubbenhauerWedrich2021}, $\Hom_{\mathbb{F}_2\TL}(\e_{v-1},\e_{w-1})$ has a basis given by elements of $\mathsf{Z}_2$ of the form $\e_{w-1}\Up{S}\Down{S'}\e_{v-1}$ where $S$ and $S'$ are down-admissible sets for $w$ and $v$, respectively, satisfying $w[S]=v[S']$.
    
    It suffices to determine down-admissible subsets for $v \in \{5,7\}$. The $2$-adic expansions are $5 = [1 \ 0 \ 1]_2$ and $7 = [1 \ 1 \ 1]_2$ respectively. When $v=5$ the only down-admissible subsets are $\emptyset$ and $\{1,0\}$ which have $v[\emptyset]=v$ and $v[\{1,0\}] = [1 \ 0 \ -1]_2=3$ respectively. As for $v=7$, we have the following down-admissibles
    \[\begin{array}{|c||c|c|c|c|}
        \hline
        S & \emptyset & \{0\} & \{1\} & \{1,0\} \\
        \hline
        v[S] & v & [1 \ 1 \ -\mkern-3.5mu 1]_2=5 & [1 \ - \mkern-3.5mu1 \ 1]_2 = 3 & [1 \ - \mkern-3.5mu1 \ - \mkern-3.5mu1]_2 = 1\\
        \hline
    \end{array}.\]
Therefore, we have the following isomorphisms.
\begin{align*}
	\Hom_{\textbf{Tilt}}(T_4,T_6) \cong&\  \text{span}_{\kk}(\e_6 U_{\{1\}}D_{\{1,0\}} \e_4, \  \e_6U_{\{0\}}\e_4),\\
	\Hom_{\textbf{Tilt}}(T_6,T_4) \cong&\  \text{span}_{\kk}(\e_4 U_{\{1,0\}}D_{\{1\}}\e_6, \ \e_4D_{\{0\}}\e_6),\\
	\End_{\textbf{Tilt}}(T_4) \cong&\  \text{span}_{\kk}(\e_4, \ \e_4U_{\{1,0\}}D_{\{1,0\}}\e_4),\\
	\End_{\textbf{Tilt}}(T_6)\cong&\  \text{span}_{\kk}(\e_6, \ \e_6U_{\{0\}}D_{\{0\}}\e_6, \ \e_6U_{\{1\}}D_{\{1\}}\e_6, \ \e_6U_{\{1,0\}}D_{\{1,0\}}\e_6).
\end{align*}
\end{proof}

\begin{proof}[Proof of \cref{multtable}]
To determine the algebra structure of $\cA$, we will compute a multiplication table for the basis elements given in \cref{ABasis} using the relations given in \cite[theorem 3.2]{TubbenhauerWedrich2021}. A priori, there are 100 compositions to check; however, there are several short cuts which shorten this calculation: many of these compositions are immediately seen to be zero since they come from non-composable paths in $\mathtt{Z}_2$, any non-idempotent of $\End_{\Tilt}(T_n)$ squares to zero for any $T_n \in \Tilt$ by \cite[lemma 3.25]{TubbenhauerWedrich2021}, and $\mathtt{Z}_2$ has an anti-involution which makes many of these computations redundant. It therefore suffices to compute the list shown below. Here, we use (Zn) to refer to relation (n) in \cite[theorem 3.2]{TubbenhauerWedrich2021} for $1 \leq n \leq 6$, and (Z7) refers to relation (3-4) of the same theorem. 

\

\noindent$\underline{\e_6 \to \e_4 \to \e_6}$
\begin{align*}
\e_6\Up{\{0\}}\e_4 \circ \e_4\Up{\{1,0\}}\Down{\{1\}}\e_{6} &\overset{\mathrm{(Z5)}}{=} \Up{\{1,0\}}\Down{\{1,0\}}\e_6\\
\e_6\Up{\{0\}} \e_4 \circ\e_4 \Down{\{0\}}\e_6 &\eqr\Up{\{0\}}\Down{\{0\}}\e_6\\
\e_6\Up{\{1\}}\Down{\{1,0\}}\e_4 \circ \e_4 \Down{\{0\}}\e_6 &\eqr[(Z5)] \Up{\{1,0\}}\Down{\{1,0\}}\e_6\\
\e_6\Up{\{1\}}\Down{\{1,0\}}\e_4 \circ \e_4\Up{\{1,0\}}\Down{\{1\}}\e_{6} &\overset{\mathrm{(Z6)}}{=} 0
\end{align*}
$\underline{\e_4 \to \e_6 \to \e_4}$
\begin{align*}
\e_4\Up{\{1,0\}}\Down{\{1\}}\e_{6} \circ \e_6\Up{\{0\}}\e_4 			&\eqr[(Z4)] \Up{\{1,0\}}\Down{\{1,0\}}\e_4\\
\e_4\Down{\{0\}}\e_6\circ \e_6\Up{\{1\}}\Down{\{1,0\}}\e_4 			&\eqr[(Z4)] \Up{\{1,0\}}\Down{\{1,0\}}\e_4\\
\e_4\Up{\{1,0\}}\Down{\{1\}}\e_{6} \circ \e_6\Up{\{1\}}\Down{\{1,0\}}\e_4 	&\eqr[(Z6)] 0\\
\e_4\Down{\{0\}}\e_6\circ \e_6\Up{\{0\}}\e_4 					&\eqr[(Z6)] 0
\end{align*}
$\underline{\e_4 \to \e_4 \to \e_6}$
\begin{align*}
\e_6\Up{\{0\}}\e_4 \circ\e_4 \Up{\{1,0\}}\Down{\{1,0\}}\e_4 &\eqr[(Z5)] \e_6\Up{\{1\}}\Up{\{0\}}\Down{\{0\}}\Down{\{1,0\}}\e_4\eqr[(Z2)] 0\\
\e_6\Up{\{1\}}\Down{\{1,0\}}\e_4\circ \e_4\Up{\{1,0\}}\Down{\{1,0\}} \e_4&\eqr[(Z6)] 0
\end{align*}
$\underline{\e_4 \to \e_6\to \e_6}$
\begin{align*}
\e_6\Up{\{1\}}\Down{\{1\}}\e_6 \circ\e_6\Up{\{0\}}\e_4 			&\eqr[(Z4)] \Up{\{1\}}\Down{\{1,0\}}\e_4\\
\e_6\Up{\{0\}}\Down{\{0\}}\e_6 \circ\e_6 \Up{\{0\}}\e_4 	&\eqr[(Z6)]0\\
\e_6\Up{\{1,0\}}\Down{\{1,0\}}\e_6 \circ\e_6\Up{\{0\}}\e_4 		&\eqr[(Z7)]\Up{\{1,0\}}\Down{\{0\}}\Down{\{1\}}\Up{\{0\}}\e_4\\ &\eqr[(Z4)] \Up{\{1,0\}}\Down{\{0\}}\Down{\{1,0\}}\e_4\\ &\eqr[(Z2)] 0 \\
\e_6\Up{\{0\}}\Down{\{0\}}\e_6 \circ\e_6 \Up{\{1\}}\Down{\{1,0\}}\e_4 	&\eqr[(Z4)] \Up{\{0\}}\Up{\{1,0\}}\Down{\{1,0\}}\e_4 \\ &\eqr[(Z4)] \Up{\{1\}}\Up{\{0\}}\Down{\{0\}}\Down{\{1,0\}}\e_4\eqr[(Z2)] 0\\
\e_6\Up{\{1\}}\Down{\{1\}}\e_6 \circ\e_6\Up{\{1\}}\Down{\{1,0\}}\e_4 	&\eqr[(Z6)]0\\
\e_6\Up{\{1,0\}}\Down{\{1,0\}}\e_6 \circ\e_6\Up{\{1\}}\Down{\{1,0\}}\e_4&\eqr[(Z6)(Z2)] 0
\end{align*}

We now relabel the basis elements in the following tables.

\[\begin{array}{|c|c|c|c|}
\hline
    U_{\{1\}}D_{\{1,0\}} \e_4 &  U_{\{0\}}\e_4 & U_{\{1,0\}}D_{\{1\}}\e_6 & D_{\{0\}}\e_6 \\
\hline
    \gamma_1 & \gamma_2 & \beta_1 & \beta_2 \\
\hline
\end{array}\]
\[\begin{array}{|c|c|c|c|}
\hline
    U_{\{1,0\}}D_{\{1,0\}}\e_4 & U_{\{0\}}D_{\{0\}}\e_6 & U_{\{1\}}D_{\{1\}}\e_6 & U_{\{1,0\}}D_{\{1,0\}}\e_6 \\
\hline
     \delta_2 & \alpha_3 & \alpha_4 & \alpha_2\\
\hline
\end{array}\]

Finally, this yields the multiplication table for $\cA$ shown in \cref{tab:MultTable}.

\end{proof}

\section{Appendix B}\label{appendixB}

\subsection{Projective Resolution of the Unit}

Recall that the tensor unit is realized as the string module $\sM{R^0_1}$.
\begin{proposition}\label{UnitProjRes} The tensor unit $\mathbbm{1}$ has projective resolution $\bf{P}_\bullet$, for all $j \geq 0$, given by 
$$\mathbf{P}_j = \begin{cases}
    P_1^{\oplus 2k+1}, & j = 3k\\
    P_2\oplus P_1^{\oplus 2k+1}, & j = 3k+1\\
    P_1^{\oplus 2k+2}, & j = 3k+2\\
\end{cases}$$
with $d_0 = \epsilon$, the standard projection, and
\begin{center}
$$\displaystyle 
d_{3k+1} =
\begin{pmatrix}
\gamma & & & \\
\alpha & \beta\gamma & & \\
& \alpha & \ddots & \\
& & \ddots & \beta\gamma\\
& & & \alpha
\end{pmatrix}_{(2k+2)\times (2k+1)} \hspace{-36pt}
d_{3k+2} =
\begin{pmatrix}
\alpha\beta & \beta\gamma & & \\
& \alpha & \ddots & \\
& & \ddots & \beta\gamma\\
& & & \alpha
\end{pmatrix}_{(2k+2)\times (2k+2)} $$

\end{center}
\begin{center}
$$d_{3k+3} =
\begin{pmatrix}
\beta\gamma & & \\
\alpha & \ddots & \\
& \ddots & \beta\gamma \\
& & \alpha
\end{pmatrix}_{(2k+3)\times (2k+2)}$$
\end{center}
where the matrix multiplication is done on the right.

\end{proposition}

Note that the image of each \(d_i\) lies inside the radical of its target, making \(\mathbf{P}_\bullet\) a minimal resolution. Hence \(\Ext^j(\mathbbm 1, \mathbbm 1) = \Hom_\cA(\mathbf{P_j}, \mathbbm 1)\). To verify it is indeed a projective resolution, one checks the composition of the above matrices is 0.  To show exactness, we use a dimension argument relying on the following lemma.

\begin{lemma}\label{dimker}
    Let $\{M_i\}_{i=1}^n$ and $\{V_j\}_{j=1}^m$ be finite-dimensional vector spaces and suppose 
    $$\Pi: \bigoplus_{i=1}^n M_i \to \bigoplus_{j=1}^mV_j, \qquad \Pi_i: M_i \to \bigoplus_{j=1}^mV_j$$ 
    is a linear transformation. Then 
    $$\dim_\kk\ker \Pi = \sum_{i=1}^n \dim_\kk \ker \Pi_i + \sum_{i=1}^{n-1} \dim_\kk\left((\operatorname{im}\Pi_1+...+\operatorname{im}\Pi_i) \cap \operatorname{im}\Pi_{i+1}\right).$$
\end{lemma}

\begin{proof}
    Use the Rank-Nullity theorem
    and repeated use of the identity
    \(\dim_\kk(U+ V) = \dim_\kk U +\dim_\kk V-\dim_\kk \left(U\cap V\right)\).
    
\end{proof}

\begin{proof}[Proof of \cref{UnitProjRes}]
Indeed, the differentials satisfy $d_k\circ d_{k+1} = 0$. To show that $\operatorname{im }d_k = \ker d_{k-1}$ we argue by dimension, applying \cref{dimker} with $\Pi = d_k$ and $\Pi_i=d_{k,i} := d_k\circ \iota_i$ represented by the $i$th row of the matrix for $d_k$. We claim 
$$\dim_\kk((\operatorname{im} \Pi_1+\cdots+\operatorname{im}\Pi_{i}) \cap \operatorname{im}\Pi_{i+1}) = 1$$ 
for all $i=1,...,n-1$. Each $d_{k,i}$ restricts to one of the following functions on the summand which they act non-trivially. Namely, 

\renewcommand{\arraystretch}{1.45}
\setlength{\arraycolsep}{12pt}
\[\begin{array}{|c|c|c|}
\hline
    d_{k,i} & \text{basis for image} & \text{basis for kernel}\\
\hline
    [\gamma]: P_2 \to P_1 &  \gamma,\beta\gamma,\alpha\beta\gamma& \gamma\alpha\beta\\
\hline
    [\alpha \beta \quad \beta \gamma]: P_1 \to P_2 \oplus P_1 & (\alpha\beta,\beta\gamma), (\gamma\alpha\beta,0),(0,\alpha\beta\gamma) & \gamma\alpha,\alpha\beta\gamma, \beta\gamma\\
\hline 
    [\alpha \quad \beta \gamma]:  P_1 \to P_1 \oplus P_1 & (\alpha,\beta\gamma),(0,\alpha\beta\gamma),(\gamma\alpha,0), (\alpha\beta\gamma,0) & \gamma\alpha, \alpha\beta\gamma \\
\hline
    [\alpha]: P_1 \to P_1 & \alpha,\gamma\alpha,\alpha\beta\gamma & \alpha,\gamma\alpha,\alpha\beta\gamma \\
\hline 
    [\beta \gamma]: P_1 \to P_1 & \beta\gamma,\alpha\beta\gamma  & \gamma,\beta\gamma,\gamma\alpha,\alpha\beta\gamma \\
\hline
\end{array}\]
The claimed dimension of the intersections follows from the table. 

$$\dim_\kk\ker \Pi = \sum_{i=1}^n \dim_\kk \ker \Pi_i + n-1.$$

The following dimensions follow from the kernel computations in the table and rank-nullity,

$$\dim_\kk \ker d_{3k+1} = 6k+5 \implies \dim_\kk \operatorname{im} d_{3k+1} = 6k+5$$
$$\dim_\kk \ker d_{3k+2} = 6k+7 \implies \dim_\kk \operatorname{im} d_{3k+2} = 6k+5$$
$$\dim_\kk \ker d_{3k+3} = 6k+11 \implies \dim_\kk \operatorname{im} d_{3k+3} = 6k+7.$$
Comparing the dimensions of images and kernels of $d_k$ and $d_{k-1}$, respectively, forces the inclusion $\operatorname{im}d_k \subseteq \ker d_{k-1}$ to be an equality.
\end{proof}

We describe, explicitly, the first two syzygies of the unit.

\begin{lemma}\label{SyzOnetwo} The first syzygy of the monoidal unit is
    $\Omega \mathbbm{1} = \sM{\gamma^{-1}\beta^{-1}\alpha\beta} = \sM{R_2^{-1}}$, and the second is $\Omega^2\mathbbm{1} = \sM{\gamma^{-1}\beta^{-1}\alpha\gamma^{-1}} = \sM{R_3^{-1}}$.
\end{lemma}
\begin{proof}
    For the first syzygy, it is clear that $\ker \epsilon = \{\gamma,\beta\gamma, \alpha\beta\gamma,\gamma\alpha,\alpha\}$. So for $x_i \in \{\gamma,\beta\gamma, \alpha\beta\gamma,\gamma\alpha,\alpha\}$,

    $$\alpha\cdot x_i = \begin{cases}
        0, & x_i \neq \beta\gamma\\
        \alpha\beta\gamma, & x_i = \beta\gamma
    \end{cases}, \quad 
    \beta\cdot x_i = \begin{cases}
        0, & x_i \notin\{\gamma,\gamma\alpha\} \\
        \beta\gamma, & x_i = \gamma\\
        \alpha\beta\gamma, & x_i = \gamma\alpha
    \end{cases}, \quad 
    \gamma\cdot x_i = \begin{cases}
        0, & x_i \neq \alpha\\
        \gamma\alpha, &x_i = \alpha
    \end{cases},$$
or diagrammatically, 

\[\begin{tikzcd}[ampersand replacement=\&]
	\alpha \& {\gamma\alpha} \& {\alpha\beta\gamma} \& {\beta\gamma} \& \gamma
	\arrow["\gamma", from=1-1, to=1-2]
	\arrow["\beta", from=1-2, to=1-3]
	\arrow["\alpha"', from=1-4, to=1-3]
	\arrow["\beta"', from=1-5, to=1-4]
\end{tikzcd}\]

\noindent which is the module $\sM{\gamma^{-1}\beta^{-1}\alpha\beta}$.
For the second syzygy, recall that because $\cA $ is symmetric, $\tau = \Omega^2$. Then from the AR-quiver in \cref{QuiverA}, $\tau(\mathbbm1) = \sM{\gamma^{-1}\beta^{-1}\alpha\gamma^{-1}}$.
\end{proof}

\subsection{Computation of the Cohomology ring of $\cA$}

We propose three generators of the cohomology ring \(\h^\ast(\Ver_8^+)\), \(\hat x\), \(\hat y\), and \(\hat z\), and show that these are equivalent to \(x\), \(y\), and \(z\) in the Magma computation \(\h^\ast(\Ver_8^+) \cong k[x, y, z]/(y^2 - x z)\) from \cite{BensonEtingof2022} up to automorphism.

In degree $1$ we only have one map up to scalars $\hat x = (0 \quad\epsilon)^T \in \Hom_\cA (P_2 \oplus P_1,\mathbbm{1}).$  

\begin{lemma}\label{cohomA}
    There is a chain map lifting the cocycle 
    $$\hat x = (0,\epsilon)^T: P_2\oplus P_1 \to \mathbbm{1}$$
    given by 
\begin{center} 

$$\displaystyle f_{3k+1}
=
\begin{pmatrix}
0 & & \\
\operatorname{id}_{P_1} & \ddots & \\
& \ddots & 0 \\
& & \operatorname{id}_{P_1}
\end{pmatrix}_{(2k+2)\times(2k+1)}\hspace{-12pt}
f_{3k+2}
=
\begin{pmatrix}
\beta & & \\
& \operatorname{id}_{P_1} & \\
& & \ddots \\
& & & \operatorname{id}_{P_1}
\end{pmatrix}_{(2k+2)\times(2k+2)}$$
\end{center}

\begin{center}
$$f_{3k+3}
=
\begin{pmatrix}
0 & & \\
\operatorname{id}_{P_1} & \ddots & \\
& \ddots & 0 \\
& & \operatorname{id}_{P_1}
\end{pmatrix}_{(2k+3)\times(2k+2)}$$
\end{center}
for all $k\geq 0$ and where multiplication is done on the right.
\end{lemma}
\begin{proof}
Since 
$$\epsilon \circ f_1 = \begin{pmatrix}
    0\\ \text{id}_{P_1} 
\end{pmatrix} \begin{pmatrix}
    \epsilon
\end{pmatrix} = \begin{pmatrix}
    0 \\ \epsilon
\end{pmatrix} = \hat x,$$ 
it is easily checked that $f_{i}\circ d_{i+1} = d_{i} \circ f_{i+1}$ for all $i \geq 1$. 
\end{proof}

Using the lift, we can compute $[\hat x^2], [\hat x^3] \in \h^*(\Ver_{8}^{+})$ to be represented by

$$\hat x^2 = \hat x \circ f_2 = \begin{pmatrix}
    \beta & 0\\ 0 & \text{id}_{P_1}
\end{pmatrix}\begin{pmatrix}
    0 \\
    \epsilon
\end{pmatrix} = \begin{pmatrix}
    0\\ \epsilon
\end{pmatrix}: P_1 \oplus P_1 \to \mathbbm{1}.$$

$$\hat x^3 = \hat x^2 \circ f_3 = \begin{pmatrix} 0 & 0\\ \text{id}_{P_1} & 0 \\ 0 & \text{id}_{P_1}
\end{pmatrix} \begin{pmatrix} 0\\ \epsilon
\end{pmatrix} = \begin{pmatrix}
    0 \\ 0 \\ \epsilon
\end{pmatrix}: P_1^{\oplus 3} \to \mathbbm{1}$$
Let $\hat y = (\epsilon \quad 0)^T: P_1 \oplus P_1 \to \mathbbm{1}$, another degree two cocycle. Indeed, the cohomology classes $\{[\hat y], [\hat x^2]\}$ form a basis for $\h^*(\Ver_{8}^{+})_{(2)}$.

\begin{lemma}
    There is a chain map lifting the cocycle $\hat y$, given by
    \begin{center}
        $$\displaystyle g_{3k+1}= \begin{pmatrix}
        \operatorname{id}_{P_1} \\
        0 & \ddots & \\
        & \ddots & \operatorname{id}_{P_1}\\
        &&0
    \end{pmatrix}_{(2k+2)\times(2k+1)}\hspace{-12pt}
    g_{3k+2}= \begin{pmatrix}
        \beta \\
        0 & \operatorname{id}_{P_1} & \\
        & 0 & \ddots\\
        &&\ddots& \operatorname{id}_{P_1}\\
        &&&0
        \end{pmatrix}_{(2k+3)\times(2k+2)}$$
\end{center}

\begin{center}
   $$ g_{3k+3}= \begin{pmatrix}
         0 \\
         \operatorname{id}_{P_1} & \ddots \\
        0& \ddots & 0\\
        & \ddots & \operatorname{id}_{P_1}\\
        &&0
    \end{pmatrix}_{(2k+4)\times(2k+2)}$$
    
    \end{center}
for all $k \geq 0$ and where multiplication is done on the right.
\end{lemma}

\begin{proof}
    Since $\epsilon \circ g_1= \begin{pmatrix}
        \operatorname{id}_{P_1} \\ 0
    \end{pmatrix} \begin{pmatrix}
        \epsilon
    \end{pmatrix} = \begin{pmatrix}
        \epsilon \\ 0
    \end{pmatrix} = \hat y$
    it suffices to check that $g_i \circ d_{i+2} = d_i\circ g_{i+1}$ for all $i \geq 1$. 
\end{proof}

Using the lift again,
$$\hat x \hat y = \hat y \circ f_3 = \begin{pmatrix} 0 & 0\\ \text{id}_{P_1} & 0 \\ 0 & \text{id}_{P_1}
\end{pmatrix} \begin{pmatrix} \epsilon \\ 0
\end{pmatrix} = \begin{pmatrix}
    0 \\ \epsilon \\ 0
\end{pmatrix}: P_1^{\oplus 3} \to \mathbbm{1}.$$
Then let $\hat z = (\epsilon \quad 0 \quad 0)^T: P_1^{\oplus 3} \to \mathbbm{1}$. The cohomology classes $\{[\hat x^3],[\hat x \hat y],[\hat z]\}$ form a basis for $\h^*(\Ver_{8}^{+})_{(3)}$ and we will show that \([\hat x]\), \([\hat y]\), and \([\hat z]\) generate $\h^*(\Ver_{8}^{+})$. The generators \(x\), \(y\), and \(z\) given above are equal to these cohomology classes, up to an automorphism.

\begin{proposition}\label{cohomgens} The elements $[\hat x]$, $[\hat y]$ and $[\hat z]$ generate $\h^*(\Ver_{8}^{+})$ as a $\kk$-algebra. Moreover, the \(\kk\)-algebra map on \(\h^\ast(\Ver_8^+)\) sending \(x\) to \([\hat x]\), \(y\) to \([\hat y]\), and \(z\) to \([\hat z]\) is an automorphism.
    
\end{proposition}

\begin{proof}
    First, notice that $[\hat x]$, $[\hat y]$, and $[\hat z]$ satisfy the relation in the cohomology ring. As we mentioned, $\{[\hat x]\}$, $\{[\hat x^2], [\hat y]\}$ and $\{[\hat x^3], [\hat x \hat y],[\hat z]\}$ form bases for the degree $1$, $2$ and $3$ components of $\h^*(\Ver_{8}^{+})$, respectively. Then $[\hat y] = ay+bx^2$ and $[\hat z] = cz + dxy + ex^3$ for some $a,b,c,d,e \in \kk$, \(a, c\) nonzero from our choice of \(\hat y\) and \(\hat z\). Then, $y = ([\hat y]-bx^2)/a$ and $z = (a[\hat z]-dx[\hat y]-(db+ae)x^3)/(ac)$. Hence, $[\hat x]$, $[\hat y]$ and $[\hat z]$ generate $\h^*(\Ver_{8}^{+})$. Because $[\hat y^2]-[\hat x][\hat z] = 0$, the map \(k[x, y, z]/(y^2 - xz) \to H^\ast(\Ver_8^+)\) is defined, and it is surjective because the classes generate. It is then an isomorphism by comparing Hilbert series.
\end{proof}

In light of this, we will write \(x = [\hat x]\), \(y = [\hat y]\), and $z = [\hat z]$.

\newpage

\bibliographystyle{alpha}
\bibliography{References/ref.bib}
\end{document}